\documentclass[letterpaper,11pt]{article}
\usepackage[letterpaper,hmargin=28mm,vmargin=25mm]{geometry}
\usepackage{amsmath,amssymb,amsthm,mathtools,enumitem}
\DeclareTextSymbolDefault{\textsection}{OMS}
\usepackage{xcolor}
\usepackage[hyperfootnotes=false,bookmarksnumbered=true]{hyperref}
\usepackage{bookmark}
\hypersetup{pdftitle={Local connectivity and rigidity of complex polynomials},
 pdfauthor={Ning Gao and Wenjuan Peng},pdfsubject={Complex dynamics},
 pdfkeywords={Julia sets, local connectivity, rigidity, renormalization}}

\newtheorem{theorem}{Theorem}[section]
\newtheorem{lemma}{Lemma}[section]
\newtheorem{proposition}{Proposition}[section]
\newtheorem{corollary}{Corollary}[section]
\newtheorem*{ntacriterion}{Ntalampekos' criterion}
\theoremstyle{definition}
\newtheorem{definition}{Definition}[section]

\numberwithin{equation}{section}
\setlist[enumerate]{
  label=\textup{(\roman*)},ref=(\roman*),leftmargin=2.05em,
  topsep=3pt plus 1pt minus 1pt,itemsep=2pt plus 1pt,parsep=0pt
}

\makeatletter
\newcommand{\mainmark}[1]{\bookmark[level=2,dest=\@currentHref]{#1}}
\makeatother

\newcommand{\C}{\mathbb C}
\newcommand{\Chat}{\widehat{\mathbb C}}
\newcommand{\D}{\mathbb D}
\newcommand{\T}{\mathbb R/\mathbb Z}
\newcommand{\Sone}{\mathbb S^1}
\newcommand{\cl}[1]{\overline{#1}}
\newcommand{\ft}{\widetilde f}
\newcommand{\gt}{\widetilde g}

\DeclareMathOperator{\Crit}{Crit}
\DeclareMathOperator{\Comp}{Comp}
\DeclareMathOperator{\diam}{diam}
\DeclareMathOperator{\dist}{dist}
\DeclareMathOperator{\inte}{int}
\DeclareMathOperator{\orb}{orb}
\DeclareMathOperator{\Shape}{Shape}
\DeclareMathOperator{\Mod}{mod}
\DeclareMathOperator{\ecc}{ecc}

\allowdisplaybreaks[1]
\title{Local connectivity and rigidity of complex polynomials}
\author{Ning Gao\qquad\qquad Wenjuan Peng}
\date{\today}

\begin{document}
\maketitle
\begingroup
\renewcommand{\thefootnote}{}\footnotetext{\textit{MSC 2020.} Primary 37F10. Secondary 37F25, 37F31, 37F46.}
\endgroup
\vspace{2pt}
\begin{abstract}
Let $f$ be a complex polynomial with connected Julia set $J(f)$. Suppose that $f$ is at most finitely renormalizable and has no irrationally indifferent cycles. We prove that $J(f)$ is locally connected and carries no invariant line field. We also prove that if two such polynomials are combinatorially equivalent, then they are quasiconformally conjugate. In parameter space, we show that every polynomial on the boundary of a bounded hyperbolic component is at most finitely renormalizable.
\end{abstract}

\section{Introduction}\label{sec:1}

Let $f:\C\to\C$ be a complex polynomial of degree $d\ge 2$. The Fatou set $F(f)$ is the largest open subset of $\Chat$ on which the iterates of $f$ form a normal family. Its complement $J(f)=\Chat\setminus F(f)$ is the Julia set of $f$. The filled Julia set $K(f)$ consists of the points in $\C$ with bounded forward orbit. Then $J(f)=\partial K(f)$. We set $B_\infty=\C\setminus K(f)$. We write $\Crit(f)$ for the set of finite critical points of $f$ and
\[
 P_f=\overline{\bigcup_{n\ge1} f^n(\Crit(f))}\cup\{\infty\}
\]
for the postcritical set of $f$ on $\Chat$. A periodic point is parabolic if the multiplier of its cycle is a root of unity, and irrationally indifferent if the multiplier is $e^{2\pi i\alpha}$ with $\alpha\in\mathbb R\setminus\mathbb Q$.

For quadratic polynomials with connected Julia set and no irrationally indifferent cycles, Yoccoz proved local connectivity of the Julia set in the finitely renormalizable case~\cite{b25}. Douady and Hubbard constructed infinitely renormalizable quadratic polynomials whose Julia sets are not locally connected~\cite{b25}. For at most finitely renormalizable unicritical polynomials \mbox{$f_c(z)=z^d+c$} with connected Julia set and all finite periodic points repelling, Kahn and Lyubich~\cite{b18} proved local connectivity.

In arbitrary degree, Kozlovski and van Strien~\cite{b21} proved local connectivity of connected Julia sets, absence of invariant line fields and quasiconformal rigidity for finitely renormalizable polynomials with only hyperbolic periodic points. More recently, Drach and Yang~\cite{DY} established local connectivity and rigidity for atomic Siegel polynomials of bounded type.

In this paper, we are concerned with local connectivity and rigidity for finitely renormalizable polynomials that have connected Julia sets and no irrationally indifferent cycles. In particular, we allow parabolic cycles, which prevent a direct application of the expansion argument in~\cite{b21}.

We adopt the notion of renormalization introduced by Inou~\cite[\S2.1]{b17}. A polynomial-like map $G:U\to V$ is a proper holomorphic map of degree at least two between bounded topological disks with $U\Subset V$. Its filled Julia set $K(G)$ consists of the points of $U$ whose forward orbits under $G$ remain in $U$, and $J(G)=\partial K(G)$. If $G=f^q|_U$ for some $q\ge1$, then $K(G)\subset K(f)$.

\begin{definition}\label{def:1.1}\mainmark{Definition \thedefinition} Suppose that $K(f)$ is connected and let $c\in\Crit(f)$. A \textbf{renormalization} of $f$ about $c$ is a polynomial-like map $G=f^q|_U:U\to V$, $q\ge 1$, satisfying the following conditions.
\begin{enumerate}
\item $c\in U$ and $K(G)$ is connected.
\item For every $c'\in\Crit(f)$, at most one $i\in\{1,\ldots,q\}$ satisfies $c'\in f^i(U)$.
\item Either $q>1$ or $\Crit(f)\not\subset U$.
\end{enumerate}
The integer $q$ is the \textbf{period} of $G$. Two renormalizations about $c$ are equivalent if they have the same period and the same filled Julia set. We denote the set of equivalence classes by $\mathcal R(f,c)$.
\end{definition}

We say that $f$ is \textbf{infinitely renormalizable} about $c$ if $\mathcal R(f,c)$ is infinite. We call $f$ \textbf{at most finitely renormalizable} if $\mathcal R(f,c)$ is finite for every $c\in\Crit(f)$, and \textbf{nonrenormalizable} if $\mathcal R(f,c)=\varnothing$ for every $c\in\Crit(f)$. Throughout the paper, finitely renormalizable includes the nonrenormalizable case. Thus we count distinct pairs $(q,K(G))$ without first choosing a puzzle. Condition~(iii) allows $q=1$ when $U$ omits a critical point of $f$.

Our first result concerns the local connectivity of the Julia set.

\begin{theorem}\label{thm:1.1}\mainmark{Theorem \thetheorem} Let $f$ be a polynomial of degree at least two with connected Julia set. Suppose that $f$ is at most finitely renormalizable and has no irrationally indifferent cycles. Then $J(f)$ is locally connected.
\end{theorem}

Theorem~\ref{thm:1.1} gives an affirmative answer to a question of Dezotti and Roesch~\cite[\mbox{Question~1.7}]{DR} in the absence of Siegel disks.

We now turn to rigidity. Avila, Kahn, Lyubich and Shen~\cite{b1} proved combinatorial rigidity for at most finitely renormalizable unicritical polynomials with all finite periodic points repelling. The combinatorial form of the rigidity theorem of Kozlovski and van Strien~\cite{b21} uses the landing relation of rational external rays together with a compatible conjugacy on the Fatou sets.

We obtain a conjugacy on the Fatou sets by lifting an isotopy. Motivated by the notion of $c$-equivalence introduced by Cui and Tan~\cite{b10,b11}, we formulate combinatorial equivalence as a variant of Thurston equivalence. For this purpose, we slightly modify their definition of a fundamental set.

Let $f$ satisfy the hypotheses of Theorem~\ref{thm:1.1}. An open set $\mathcal D_f\subseteq F(f)$ is called a \mbox{\textbf{fundamental set}} of $f$ if
\begin{equation}\label{eq:1.1}
 f(\mathcal D_f)\subseteq\mathcal D_f,\qquad
  F(f)=\bigcup_{n\ge0} f^{-n}(\mathcal D_f),
\end{equation}
and $\mathcal D_f\cap B\Subset B$ for every attracting or superattracting periodic Fatou component $B$, including $B_\infty\cup\{\infty\}$.

In the following definition, we require the isotopy to be stationary on a fundamental set as well as on the postcritical set.

\begin{definition}\label{def:1.2}\mainmark{Definition \thedefinition} Let $f$ and $g$ satisfy the hypotheses of Theorem~\ref{thm:1.1}. We say that $f$ and $g$ are \textbf{combinatorially equivalent} if there exist fundamental sets $\mathcal D_f$ and $\mathcal D_g$ of $f$ and $g$, respectively, and two orientation-preserving homeomorphisms $h_0,h_1:\Chat\to\Chat$ fixing infinity such that $h_0(\mathcal D_f)=\mathcal D_g$ and
\[
 h_0\circ f=g\circ h_1,\qquad h_0\simeq h_1\quad\text{rel }(P_f\cup\mathcal D_f).
\]
Here each map in the isotopy agrees with $h_0$ on $P_f\cup\mathcal D_f$.
\end{definition}

We remark that Cui and Tan~\cite{b11} require the first homeomorphism in a $c$-equivalence between semi-rational maps to be holomorphic on a fundamental set. In Definition~\ref{def:1.2}, we impose no such condition on $h_0$ and allow $P_f$ to have infinitely many accumulation points.

In what follows, all conjugacies on $\Chat$ are understood to preserve orientation and fix infinity.

\begin{theorem}\label{thm:1.2}\mainmark{Theorem \thetheorem} Let $f$ and $g$ be polynomials of the same degree satisfying the hypotheses of Theorem~\ref{thm:1.1}. The following conditions are equivalent.
\begin{enumerate}
\item $f$ and $g$ are combinatorially equivalent.
\item $f$ and $g$ are topologically conjugate.
\item $f$ and $g$ are quasiconformally conjugate.
\end{enumerate}
\end{theorem}

The return estimates used to prove quasiconformal rigidity also allow us to exclude invariant line fields on the Julia set.

A measurable Beltrami differential $\mu(z)\,d\bar z/dz$ on $\Chat$ is called a \textbf{line field} on $J(f)$ if $|\mu|=1$ on a measurable set $\Lambda\subset J(f)$ of positive area and $\mu=0$ elsewhere. It is called $f$\textbf{-invariant} if $f^*\mu=\mu$ almost everywhere on $\Chat$.

\begin{theorem}\label{thm:1.3}\mainmark{Theorem \thetheorem} Let $f$ satisfy the hypotheses of Theorem~\ref{thm:1.1}. Then $J(f)$ carries no invariant line field.
\end{theorem}

Ye, Chen and Zhao have proposed a proof of the No Invariant Line Fields Conjecture for rational maps.\stepcounter{footnote}\hyperlink{yechen}{\textsuperscript{\thefootnote}}\footnotetext{\hypertarget{yechen}{}Z.~Ye, Z.~Chen and X.~Zhao, \textit{No Invariant Line Fields. Part II. Rational Maps}, Hexagon preprint 2612.05773v2 (2026), Theorem~1.1.} If confirmed, it would imply Theorem~\ref{thm:1.3} for all polynomials of degree at least two. Our proof is independent of their argument.

In the proof of Theorem~\ref{thm:1.2}, we show that a topological conjugacy which is conformal on the Fatou set is quasiconformal on $\Chat$. Its Beltrami coefficient is $f$-invariant and hence vanishes almost everywhere on $J(f)$ by Theorem~\ref{thm:1.3}. We thus obtain the following affine rigidity result.

\begin{corollary}\label{cor:1.2}\mainmark{Corollary \thecorollary} Let $f$ and $g$ satisfy the hypotheses of Theorem~\ref{thm:1.2}.
\begin{enumerate}
\item Let $h$ be a topological conjugacy from $f$ to $g$. If $h$ is conformal on $ F(f)$, then $h$ is affine.
\item Suppose that $h_0$ and $h_1$ realize a combinatorial equivalence from $f$ to $g$. If $h_0$ is holomorphic on $\mathcal D_f$, then there exists an affine conjugacy $h$ from $f$ to $g$ such that $h=h_0$ on $P_f\cup\mathcal D_f$.
\end{enumerate}
\end{corollary}

We now consider local connectivity and rigidity for polynomials on the boundaries of bounded hyperbolic components. Let $\mathrm{Poly}_d$ be the space of monic centered complex polynomials of degree $d\ge 2$, and let $\mathcal C_d$ be its connectedness locus, consisting of the maps $f$ for which $K(f)$ is connected. A polynomial is \textbf{hyperbolic} if every critical orbit converges to an attracting cycle on $\Chat$. A \textbf{hyperbolic component} is a connected component of the hyperbolic locus in $\mathrm{Poly}_d$. A hyperbolic component is bounded if and only if it is contained in $\mathcal C_d$~\cite[\S2]{b26}.

Since $\mathcal C_d$ is compact~\cite[\S2]{b26}, every polynomial on the boundary of a bounded hyperbolic component has connected Julia set. Hence, in the absence of irrationally indifferent cycles, it suffices to establish finite renormalizability in order to apply Theorems~\ref{thm:1.1}--\ref{thm:1.3}. The following theorem holds without any restriction on the multipliers of periodic points.

\begin{theorem}\label{thm:1.4}\mainmark{Theorem \thetheorem} Let $\mathcal H\subset\mathrm{Poly}_d$ be a bounded hyperbolic component. Then every $f\in\partial\mathcal H$ is at most finitely renormalizable.
\end{theorem}

\begin{samepage}
Combining Theorems~\ref{thm:1.1}, \ref{thm:1.3} and~\ref{thm:1.4}, we have the following corollary.

\begin{corollary}\label{cor:1.3}\mainmark{Corollary \thecorollary} Let $\mathcal H\subset\mathcal C_d$ be a hyperbolic component. If $f\in\partial\mathcal H$ has no irrationally indifferent cycles, then $J(f)$ is locally connected and carries no invariant line field.
\end{corollary}
\end{samepage}

Cao, Wang and Yin~\cite[Theorems~1.1 and~1.2]{b8} proved local connectivity and a rigidity theorem for polynomials on the regular part of the boundary of the central hyperbolic component. Corollary~\ref{cor:1.3} and the following rigidity result apply to polynomials without irrationally indifferent cycles on the boundaries of arbitrary bounded hyperbolic components.

\begin{corollary}\label{cor:1.4}\mainmark{Corollary \thecorollary} Let $f,g\in\mathrm{Poly}_d$ lie on the boundaries of two bounded hyperbolic components (they may be the same). Suppose that neither map has an irrationally indifferent cycle. If $h_0,h_1$ realize a combinatorial equivalence from $f$ to $g$ and $h_0$ is holomorphic on $\mathcal D_f$, then
\[
 g(\zeta z)=\zeta f(z),\qquad\text{where}\qquad
 \zeta=\lim_{z\to\infty}\frac{h_0(z)}{z},\quad \zeta^{d-1}=1.
\]
In particular, if $h_0(z)/z\to1$ as $z\to\infty$, then $f=g$.
\end{corollary}

We now outline the proofs. To prove Theorem~\ref{thm:1.1}, we construct Zeng's puzzle~\cite{b33} for a suitable iterate $\ft$ of $f$ and show that every puzzle end is a singleton. A non-singleton periodic end yields a polynomial-like restriction $G=f^q|_U$ with $K(G)$ connected, $K(G)\subset J(f)$ and $K(G)\subsetneq K(f)$. Moreover, $K(G)$ contains no biaccessible fixed point of $\ft$ at which all landing external rays are fixed. Although $G$ need not be a renormalization in the sense of Definition~\ref{def:1.1}, we show that $f^i(K(G))$ contains the filled Julia set of a renormalization of $f$ for some $0\le i<q$. By finite renormalizability, we can choose finitely many biaccessible periodic orbits whose union intersects every such $K(G)$. Choosing $\ft$ to fix these points and all external rays landing there rules out non-singleton periodic ends. Hence every preperiodic end is a singleton.

We cannot rely directly on the hyperbolicity argument of Kozlovski and van Strien~\cite[\S2.2]{b21} in the presence of parabolic cycles. Let $E$ be a wandering end. If $E$ satisfies the bounded degree condition, we apply Zeng's shrinking criterion~\cite[Lemma~3.3]{b33}, using univalent iterates near repelling or parabolic fixed points to obtain the required compact containment. In the remaining case, we show that the orbit of $E$ visits every puzzle piece containing a certain combinatorially recurrent critical end infinitely often. The key observation is that it visits only finitely many first return domains of each puzzle piece. This finiteness enables us to construct a generalized polynomial-like map $T$ of finite type such that some forward image of $E$ is a wandering component of $K(T)$. Lyubich's generalized straightening theorem~\cite[\S3.5]{L} and the Main Theorem of Qiu and Yin~\cite{QY} imply that this component, and hence $E$, is a singleton.

For Theorem~\ref{thm:1.2}, we first construct a conjugacy on the Fatou sets by successively lifting the isotopy in Definition~\ref{def:1.2}. Using local connectivity and the dynamics near repelling and parabolic points, we recover the landing relation of rational external rays and establish equicontinuity of the lifts and their inverses. The lifts thus converge uniformly to a topological conjugacy on the sphere.

We next modify a given topological conjugacy on the Fatou set to obtain a uniform quasiconformal bound while preserving its values on the Julia set. In parabolic basins, the expansion argument for Blaschke products in~\cite[Lemma~3.1]{b21} fails.  To overcome this difficulty, we lift an isotopy of the quotient cylinder that fixes an additional marked point. The two conjugacies then agree on the corresponding grand orbit and hence on the boundary of each component of the basin.

Combining bounded-degree estimates with geometric bounds from the KSS nest construction~\cite{PQRTY}, we control the eccentric distortion of the modified conjugacy on $J(f)$ outside a countable set. Ntalampekos' criterion~\cite{b27} then yields global quasiconformality. Straightening the induced maps of Lemma~\ref{lem:6.2} as in~\cite[\S3.5]{L} reduces Theorem~\ref{thm:1.3} to the case of Cantor Julia sets treated by Yin and Zhai~\cite{YZ}.

The proof of Theorem~\ref{thm:1.4} rests on the incompatibility between infinite renormalizability on $\partial\mathcal H$ and the common Fatou mapping scheme of $\mathcal H$. For an infinitely renormalizable boundary map, Inou's finiteness theorem~\cite[Theorem~3.5]{Inou2002} and Lemma~\ref{lem:7.1} yield a pair of rational external rays separating two points on a critical orbit. This separation persists under perturbation into $\mathcal H$, where the corresponding points lie in the same bounded Fatou component by the mapping scheme.

The paper is organized as follows. In Section~\ref{sec:2}, we recall the puzzle construction and define its ends. Section~\ref{sec:3} establishes a shrinking criterion for puzzle pieces, which we use in Section~\ref{sec:4} to prove Theorem~\ref{thm:1.1}. In Section~\ref{sec:5}, we construct a topological conjugacy from a combinatorial equivalence and modify it on the Fatou set. Theorem~\ref{thm:1.3} is proved in Section~\ref{sec:6}, where we also complete the proof of Theorem~\ref{thm:1.2} and deduce Corollary~\ref{cor:1.2}. Finally, in Section~\ref{sec:7}, we establish Theorem~\ref{thm:1.4} and obtain Corollaries~\ref{cor:1.3} and~\ref{cor:1.4}.

\medskip
\noindent Throughout the paper, a \textbf{continuum} is a nonempty compact connected set. A compact subset of the plane is \textbf{full} if its complement is connected. We denote by $\operatorname{Comp}_X A$ the component of $A$ containing $X$, when it exists. We write $\orb_f(x)=\{f^t(x):t\geq 0\}$ and denote the $\omega$-limit set of $x$ under $f$ by $\omega_f(x)$. Let $B(z,r)$ denote the open Euclidean disk of radius $r$ centered at $z$.

\medskip
\noindent\textbf{Acknowledgments.} This work was inspired by the discussion with Yan Gao. We are deeply grateful to him for his suggestions. The second author is supported by the NSFC Grant Nos. 12671099, 12271115 and 12288201.

\medskip
\noindent\textbf{Use of artificial intelligence.} Discussions with ChatGPT (OpenAI, GPT-6.2) drew our attention to the applicability of Inou's finiteness theorem (Theorem~\ref{thm:7.1}) in the proof of Theorem~\ref{thm:1.4}. ChatGPT also assisted with language editing.

\section{Puzzles and ends}\label{sec:2}

Throughout Sections~\ref{sec:2} and~\ref{sec:3}, let $f$ be a polynomial of degree at least two with connected Julia set and no irrationally indifferent cycles. In this section, we construct the puzzle following \cite[\S2.1]{b33} and define its ends.

Let $\Phi_f:B_\infty\to\C\setminus\cl{\D}$ be a B\"ottcher coordinate, so that $\Phi_f(f(z))=\Phi_f(z)^{\deg f}$. For $\theta\in\T$, the \textbf{external ray} of angle $\theta$ is $R_f(\theta)=\Phi_f^{-1}(\{re^{2\pi i\theta}\mid r>1\})$. We call $R_f(\theta)$ rational if $\theta\in\mathbb Q/\mathbb Z$. We say that $R_f(\theta)$ lands at $z$ if $\Phi_f^{-1}(re^{2\pi i\theta})\to z$ as $r\to1$. A point of $J(f)$ is \textbf{biaccessible} if at least two distinct external rays land at it. 

By Roesch and Yin~\cite[Theorem~A]{b29}, every bounded periodic Fatou component is a Jordan domain. For each such component $B$, let $\gamma_B:\cl{\D}\to\cl{B}$ be the continuous extension of a Riemann map $\D\to B$. For $\zeta\in\Sone$, remove $\gamma_B(\zeta)$ and all external rays landing at $\gamma_B(\zeta)$ from $\C$. Let $\widetilde B_\zeta$ be the component of the remaining set that contains $B$. Set $L_\zeta=K(f)\cap(\C\setminus\widetilde B_\zeta)$. If $L_\zeta$ is not a singleton, we call it a \textbf{limb} and call $\gamma_B(\zeta)$ its \textbf{root}. By the limb decomposition of Roesch and Yin \cite[Theorem~B]{b29} (see also \cite[Theorem~2.1]{b33}), each $L_\zeta$ is a full continuum and
	\[
	K(f)=\cl{B}\cup\bigcup_{\zeta\in\Sone}L_\zeta
	\quad\text{and}\quad L_\zeta\cap\cl{B}=\{\gamma_B(\zeta)\}.
	\]
For each $B$, only finitely many roots are periodic.

As in \cite[\S2.1]{b33}, we replace $f$ by a suitable iterate, still denoted by $f$, such that the following conditions hold.
\begin{enumerate}[label=(A\arabic*),ref=(A\arabic*)]
	\item\label{A1} Every periodic Fatou component is fixed.
	\item\label{A2} Every periodic root of a limb of a bounded periodic Fatou component is fixed.
\end{enumerate}
In particular, every attracting or parabolic periodic point is fixed. Indeed, let $z$ be such a point of period $p$, and let $B$ be an immediate attracting or parabolic Fatou component of $f^p$ associated with $z$. By \ref{A1}, we have $f(B)=B$. For $w\in B$, both $f^{np}(w)$ and $f^{np}(f(w))$ tend to $z$. As $f^{np}(f(w))=f(f^{np}(w))$, continuity implies $f(z)=z$.

The sets $K(f)$ and $J(f)$ and the absence of irrationally indifferent cycles are unchanged under this iteration. We use this iterate through the end of Section~\ref{sec:3}.

For each bounded fixed Fatou component $B$, set $d_B=\deg(f|_B)$. We construct an internal graph $\Gamma_B$ as follows. Suppose first that $B$ is attracting or superattracting. Choose a Jordan disk $D\Subset B$ containing the fixed point in $B$ such that $f(D)\Subset D$ and $\partial D\cap P_f=\varnothing$. Let $D_s$ be the component of $(f|_B)^{-s}(D)$ containing $D$. For all sufficiently large $s$, this is a Jordan disk containing all critical points in $B$. As $f|_{\partial B}$ has degree $d_B\ge2$, it has a fixed point. Following \cite[\S2.1]{b33}, we choose a Jordan arc $\gamma$ joining $\partial f(D_s)$ to a fixed point on $\partial B$. Its interior lies in $B\setminus f(D_s)$, and $\gamma$ satisfies $\gamma\subset f(\gamma)$ and $f(\gamma\setminus D_s)\subset\gamma$.
The preimage of $\gamma$ in $B$ consists of $d_B$ disjoint arcs in $B\setminus D_s$. Set $\Gamma_B=\partial D_s\cup\cl{(f|_B)^{-1}(\gamma)}$. Then $\#(\Gamma_B\cap\partial B)=d_B$.

If $B$ is parabolic, let $z\in\partial B$ be its parabolic fixed point. By the Leau--Fatou flower theorem \cite[\S7]{b24}, there exists an attracting petal $D\subset B$ such that $D$ is a Jordan disk mapped onto a right half-plane by a Fatou coordinate and $(\partial D\setminus\{z\})\cap P_f=\varnothing$. Again let $D_s$ be the component of $(f|_B)^{-s}(D)$ containing $D$. Take $s$ large enough that all critical points in $B$ lie in $D_s$. Then $\Gamma_B:=\partial D_s$ is a Jordan curve. The set $\Gamma_B\cap\partial B$ contains at most $d_B^s$ points, each eventually mapped to $z$.

Set $d=\deg f$. If $\inte K(f)=\varnothing$, there are no internal graphs. In this case, all periodic points in $\C$ are repelling, so $f$ has $d$ distinct fixed points in $\C$ but only $d-1$ fixed external rays. Hence there exists a fixed point $a\in\C$ at which no fixed external ray lands. By \cite[Theorem~2.1]{b19}, some external ray $R$ lands at $a$. Then $R$ and $f(R)$ are distinct external rays landing at $a$, so $a$ is biaccessible.

For $u>0$, let $\mathcal E=\Phi_f^{-1}(\{w\mid |w|=e^u\})$ be the equipotential of level $u$. Let $\Theta$ consist of the angles of all external rays landing at points of $\bigcup_B(\Gamma_B\cap\partial B)$ or at biaccessible fixed points. Define
\[
\Gamma=\mathcal E\cup\bigcup_B\Gamma_B
\cup\bigcup_{\theta\in\Theta}\cl{R_f(\theta)}.
\]
Only finitely many points occur in the definition of $\Theta$, and only finitely many external rays land at each of them. Thus $\Theta$ is finite and $\Gamma$ is a finite graph.

Let $Z$ be the set of fixed points of $f$ in $\Gamma\cap J(f)$. Each internal graph contains a fixed point of $f$ in $J(f)$. If there are no internal graphs, the biaccessible fixed point $a$ belongs to $\Gamma$. In either case, $Z\ne\varnothing$. For $n\ge0$, set $Z_n=f^{-n}(\Gamma)\cap J(f)$ and $Z_\infty=\bigcup_{n\ge0}f^{-n}(Z)$. Since $f$ fixes every point of $Z$, we have $Z\subset Z_n$ for every $n\ge0$. For each bounded fixed Fatou component $B$, we have $f(\Gamma_B\cap\partial B)\subset\Gamma_B\cap\partial B$ by construction. It follows that $f(Z_0)\subset Z_0$ and $d\Theta\subset\Theta$.

A \textbf{puzzle piece of depth} $n$ is a component of $\C\setminus f^{-n}(\Gamma)$ that intersects $J(f)$. Let $\mathcal P_n$ denote the collection of these pieces. As $f^{-n}(\Gamma)$ is a finite graph, $\mathcal P_n$ is finite, and the closures of its pieces cover $J(f)$. For $x\in J(f)\setminus f^{-n}(\Gamma)$, there exists a unique puzzle piece of depth $n$ containing $x$, denoted by $P_n(x)$.

The puzzle pieces have the following properties.
\begin{enumerate}[label=(P\arabic*),ref=(P\arabic*)]
	\item\label{P1} Every puzzle piece is a bounded Jordan disk.
	\item\label{P2} If $P_n\in\mathcal P_n$ and $n\ge1$, then $f(P_n)\in\mathcal P_{n-1}$ and $f:P_n\to f(P_n)$ is proper.
	\item\label{P3} If $P_m\in\mathcal P_m$, $P_n\in\mathcal P_n$ and $m\ge n$, then either $P_m\cap P_n=\varnothing$ or $P_m\subset P_n$.
	\item\label{P4} If $P_m\subset P_n$ are puzzle pieces with $m>n$, then
	\[
	P_m\Subset P_n \quad\text{if and only if}\quad
	\partial P_m\cap\partial P_n\cap J(f)=\varnothing.
	\]
	\item\label{P5} Every puzzle piece $P$ is \textbf{nice}, that is, $f^t(\partial P)\cap P=\varnothing$ for all $t\ge1$.
	\item\label{P6} For every $P_n\in\mathcal P_n$, the set $\partial P_n\cap J(f)$ is a finite subset of $Z_\infty$.
\end{enumerate}

Properties \ref{P1}--\ref{P4} follow from \cite[\S2.1]{b33}. To prove \ref{P5}, let $\alpha$ be a boundary arc of $P_n$ and let $t\ge1$. If $t\le n$, then $f^t(\alpha)$ lies on the boundary of a puzzle piece of depth $n-t$ by \ref{P2}. If $t>n$, then $f^n(\alpha)\subset\Gamma$. By construction, each point of $f^t(\alpha)$ lies on $\Gamma$, in some $D_s$ or outside $\mathcal E$. In either case, $f^t(\alpha)\cap P_n=\varnothing$. Hence $P_n$ is nice. For \ref{P6}, note that $Z_0=\Gamma\cap J(f)$ is finite and every point of $Z_0$ eventually maps into $Z$. Thus $Z_n=f^{-n}(Z_0)$ is finite and contained in $Z_\infty$. Since $\partial P_n\cap J(f)\subset Z_n$, property \ref{P6} follows.

We follow the definitions of ends in \cite[Definition~2.2]{b33}. For $z\in Z_\infty$, set
\[
Y_n(z)=\bigcup\{\cl{P}\mid P\in\mathcal P_n,\ z\in\cl{P}\}
\quad\text{and}\quad e(z)=\bigcap_{n\ge0}Y_n(z).
\]
The set $e(z)$ is called the \textbf{satellite end} associated with $z$. By \ref{P3}, $Y_{n+1}(z)\subset Y_n(z)$ for every $n\ge0$. For $z\in J(f)\setminus Z_\infty$ belonging to no satellite end, we define the \textbf{primitive end} associated with $z$ by $e(z)=\bigcap_{n\ge0}\cl{P_n(z)}$.

\begin{lemma}[{\cite[Lemma~2.4]{b33}}]\label{lem:2.1} Every end is a full continuum contained in $J(f)$. The map $f$ sends satellite and primitive ends onto satellite and primitive ends, respectively. Moreover, $f(e(z))=e(f(z))$. For every primitive end $e(z)$ and every $n\ge0$, there exists $m>n$ such that $P_m(z)\Subset P_n(z)$. Two primitive ends that intersect are equal.
\end{lemma}

Every point of $J(f)$ belongs to an end. By Lemma~\ref{lem:2.1}, each primitive end $E$ is compactly contained in a unique puzzle piece of each depth $n$, denoted by $P_n(E)$. For every $t\ge0$, the set $f^t(E)$ is disjoint from puzzle boundaries. Hence
\[
f^t(z)\in P_n(E)\quad\text{if and only if}\quad f^t(E)\subset P_n(E)
\]
for any $z\in E$. Since intersecting primitive ends coincide, $f^p(E)=E$ if and only if $f^p(z)\in E$ for $z\in E$ and $p\ge1$.

An end $E$ is called \textbf{periodic} if $f^p(E)=E$ for some $p\ge1$, \textbf{preperiodic} if $f^t(E)$ is periodic for some $t\ge0$, and \textbf{wandering} if $f^s(E)\cap f^t(E)=\varnothing$ for all $0\le s<t$. Every satellite end is preperiodic because $f(e(z))=e(f(z))$ for $z\in Z_\infty$. By Lemma~\ref{lem:2.1}, any two iterates of a primitive end are disjoint or equal. Thus each primitive end is either preperiodic or wandering. We call an end $E$ \textbf{critical} if $E\cap\Crit(f)\ne\varnothing$.

A wandering end $E$ \textbf{accumulates combinatorially} on $e(z)$, written $E\to e(z)$, if for every $n\ge0$, there exist infinitely many $t\ge0$ such that
\[
f^t(E)\subset
\begin{cases}
	P_n(z),&\text{if $e(z)$ is primitive,}\\
	Y_n(z),&\text{if $e(z)$ is satellite.}
\end{cases}
\]
A wandering primitive end $E$ is \textbf{combinatorially recurrent} if $E\to E$.

\section{A shrinking criterion for puzzle pieces}\label{sec:3}

In this section, we first establish a criterion for every end to be a singleton. We then deduce that the diameters of nested puzzle pieces tend to zero.

\begin{proposition}\label{prop:3.1}
Suppose that for every polynomial-like restriction $G=f^q|_U$, $q\ge1$, with $K(G)$ connected, $K(G)\subset J(f)$ and $K(G)\subsetneq K(f)$, the intersection $K(G)\cap Z$ contains a point $a$ such that $f$ fixes every external ray landing at $a$. Then every end is a singleton.
\end{proposition}

\subsection{Preperiodic  ends}\label{sub:3.1}
By Lemma~\ref{lem:2.1}, every preperiodic end eventually maps onto either a periodic primitive end or a satellite end $e(z)$ with $z\in Z$. It therefore suffices to consider these two types of ends.

\begin{lemma}\label{lem:3.1}
	Let \(E\) be a periodic primitive end. If \(E\) is not a singleton, then some iterate of \(f\) has a polynomial-like restriction \(G\) such that $K(G)=E\subset J(f)$ and $K(G)\cap Z=\varnothing$.
\end{lemma}
\begin{proof}
	Suppose that $E$ is not a singleton. Let $p\ge1$ satisfy $f^p(E)=E$. By Lemma~\ref{lem:2.1} and \ref{P3}, there is a positive multiple $q$ of $p$ such that $P_q(E)\Subset P_0(E)$. Set $g=f^q$ and $D_j=P_{jq}(E)$ for $j\ge0$. Then $g(E)=E$ and $\bigcap_{j\ge0}\cl{D_j}=E$. By \ref{P2} and \ref{P3}, $D_{j+1}$ is the component of $g^{-1}(D_j)$ containing $E$, and $g:D_{j+1}\to D_j$ is proper. As $D_1\Subset D_0$, properness implies $D_{j+1}\Subset D_j$ for every $j\ge0$.
	
	Since $\Crit(g)$ is finite and the sets $\cl{D_j}$ decrease to $E$, we can choose $j$ sufficiently large that $\Crit(g)\cap\cl{D_{j+1}}\subset E$. Set $G=g|_{D_{j+1}}:D_{j+1}\to D_j$. If $\deg G=1$, its inverse $\psi:D_j\to D_{j+1}\Subset D_j$ is holomorphic and satisfies $\psi(E)=E$. By the Schwarz--Pick lemma, $\psi$ strictly decreases the hyperbolic distance between distinct points of $D_j$. As $E$ is compact and contains at least two points, this contradicts $\psi(E)=E$.
	
	Therefore $\deg G\ge2$, so $G$ is polynomial-like. Every critical point of $G$ lies in $E$ and remains there under iteration of $G$. By the connectedness criterion for polynomial-like maps~\cite{b12}, $K(G)$ is connected. As $g(E)=E$, we have $E\subset K(G)$. For every $k\ge0$, the connected set $K(G)$ lies in $g^{-k}(D_{j+1})$ and contains $E$. It therefore lies in the component $D_{j+k+1}$ containing $E$. Thus $K(G)\subset\bigcap_{k\ge0}D_{j+k+1}=E$, so $K(G)=E$.
	
	By Lemma~\ref{lem:2.1}, $E\subset J(f)$ and $E\Subset P_0(E)$. Since $Z\subset\Gamma$, we have $K(G)\cap Z=\varnothing$.
\end{proof}

We now turn to satellite ends and first consider points $z\in Z$ at which all landing external rays are fixed by $f$. The theorem below follows from Blokh and Oversteegen \cite[Corollary~4.3(2)]{b5} (see also \cite[Theorem~7.5.2]{b4}).

\begin{theorem}\label{thm:3.1}
Let $g$ be a polynomial of degree at least two with connected Julia set, and let $X\subset J(g)$ be a full continuum with $g(X)=X$. Suppose that every fixed point of $g$ in $X$ is repelling or parabolic, and that all external rays landing at these fixed points are fixed by $g$. Then $X$ is a singleton.
\end{theorem}

\begin{lemma}\label{lem:3.2}
If $z\in Z$ and every external ray landing at $z$ is fixed by $f$, then $e(z)=\{z\}$.
\end{lemma}
\begin{proof}
	Set $E=e(z)$. By Lemma~\ref{lem:2.1}, $E\subset J(f)$ is a full continuum containing $z$, and $f(E)=E$. Suppose that $E$ is not a singleton. As $f$ has no irrationally indifferent cycles, every fixed point in $E$ is repelling or parabolic. By Theorem~\ref{thm:3.1}, there exists a fixed point $a\in E$ at which not all landing external rays are fixed by $f$. In particular, $a\ne z$.
	
	The external rays landing at $a$ form a finite set permuted by $f$~\cite[\S18]{b24}. Thus $a$ is biaccessible and all these rays belong to $\Gamma$. Together with $a$, they divide the plane into sectors. Let $S$ be the sector containing $z$. Every depth-zero puzzle piece $P_0$ such that $z\in\cl{P_0}$ intersects $S$ and is disjoint from $\partial S$. Hence $P_0\subset S$ by connectedness. It follows that $E\subset Y_0(z)\subset\cl S$. Since $\partial S\cap J(f)=\{a\}$, we have $E\setminus\{a\}\subset S$.
	
	As $f$ is conformal at $a$ and preserves the cyclic order of the landing rays, it permutes them by a nontrivial cyclic shift. Thus $f$ maps points of $S$ sufficiently close to $a$ into a different sector. Since $a$ is an accumulation point of $E\setminus\{a\}$, this contradicts $f(E)=E$.
\end{proof}

Let $z\in Z$ lie on the boundary of a bounded fixed Fatou component $B$. If only one external ray lands at $z$, then $f$ fixes it. Otherwise, $f(B)=B$ implies that $f$ locally preserves the sector containing $B$ at $z$. Since $f$ preserves the cyclic order of the landing rays, it fixes all of them. Hence $e(z)=\{z\}$ by Lemma~\ref{lem:3.2}. In particular, this holds for every parabolic point in $Z$, since each such point lies on the boundary of a bounded fixed Fatou component by \ref{A1}.

It remains to consider repelling points $z\in Z$ at which the landing external rays have a common period $p\ge2$. For this purpose, we use the following version of a result of Blokh, Oversteegen, Ptacek and Timorin~\cite[Theorem~B]{b6}.

\begin{theorem}\label{thm:3.2}
	Let $g$ be a polynomial of degree at least two and let $Y\subset K(g)$ be a non-singleton full continuum satisfying $g(Y)=Y$. Then the following conditions are equivalent.
	\begin{enumerate}[label=\textup{(\roman*)}]
		\item $Y$ is the filled Julia set of a polynomial-like restriction $G=g|_U:U\to V$, where $U\Subset V$ are bounded Jordan disks.
		\item $Y$ is a component of $g^{-1}(Y)$ and $g|_Y$ is not one-to-one. Moreover, $Y$ contains the immediate basin of every attracting periodic point in $Y$ and every periodic parabolic Fatou component attached to a parabolic periodic point in $Y$.
	\end{enumerate}
	Here attracting periodic points include superattracting periodic points. A periodic parabolic Fatou component is attached to $a$ if the iterates of its first return map converge to $a$.
\end{theorem}

\begin{lemma}\label{lem:3.3}
	Let $z\in Z$ be a repelling fixed point at which all landing external rays have a common period $p\ge2$. If $e(z)$ is not a singleton, then $f^p$ has a polynomial-like restriction $G$ such that $K(G)$ is connected,
	\[
	K(G)\subset J(f)\quad\text{and}\quad K(G)\cap f(K(G))=\{z\}.
	\]
	In particular, $K(G)\subsetneq K(f)$ and $K(G)\cap Z=\{z\}$.
\end{lemma}
\begin{proof}
	Suppose that $e(z)$ is not a singleton. Set $g=f^p$. The external rays landing at $z$, together with $z$, divide the plane into sectors. The boundary of each sector intersects $K(f)$ only at $z$. Choose $w\in e(z)\setminus\{z\}$ and let $S_0$ be the sector containing $w$.
	
	Set $X=e(z)\cap\cl{S_0}$. Since $e(z)$ is connected and $X\cap(e(z)\setminus S_0)=\{z\}$, we obtain that $X$ is connected. Moreover, $z,w\in X$. Fix $x\in X\setminus\{z\}$ and $j\ge0$. Since $x\in Y_{jp}(z)$, there exists a puzzle piece $P_{jp}$ of depth $jp$ such that $z,x\in\cl{P_{jp}}$. As $g$ fixes every external ray landing at $z$, we have $\partial S_0\subset g^{-j}(\Gamma)$. Hence $P_{jp}\subset S_0$. Since $g^j$ preserves $S_0$ locally at $z$, the depth-0 puzzle piece $g^j(P_{jp})$ intersects $S_0$. It is disjoint from $\partial S_0$ and hence contained in $S_0$. Thus $g^j(x)\in\cl{S_0}$.
	
	Define
	\[
	\mathcal X=\{x\in K(f)\mid g^j(x)\in\cl{S_0}
	\text{ for all }j\ge0\}
	\quad\text{and}\quad Y=\Comp_z\mathcal X.
	\]
	Since $X$ is connected and $z\in X\subset\mathcal X$, we have $X\subset Y$. In particular, $Y$ is not a singleton.
	
	Note that $\mathcal X$ is compact. Set $W_0=\C\setminus\cl{S_0}$. Then
	\[
	\C\setminus\mathcal X
	=B_\infty\cup\bigcup_{j\ge0}g^{-j}(W_0).
	\]
	Each component of $g^{-j}(W_0)$ maps properly onto the unbounded domain $W_0$. It is therefore unbounded and intersects $B_\infty$. Since $B_\infty$ is connected, so is $\C\setminus\mathcal X$. Hence $\mathcal X$ and its component $Y$ are full.
	
	We show that $g(Y)=Y$ and $Y=\Comp_z g^{-1}(Y)$. Since $g(Y)$ is a connected subset of $\mathcal X$ containing $z$, we have $g(Y)\subset Y$. Let $\widetilde Y=\Comp_z g^{-1}(Y)$. Then $Y\subset \widetilde Y\subset K(f)$ and $g(\widetilde Y)=Y$ by \cite[Theorem~2.3]{b5}. The local inverse of $g$ fixing $z$ preserves $S_0$ near $z$. As $g(\widetilde Y)=Y\subset\cl{S_0}$, the set $\widetilde Y\setminus\cl{S_0}$ is disjoint from a neighborhood of $z$. Since $\partial S_0\cap K(f)=\{z\}$, this set is both open and closed in $\widetilde Y$. By connectedness, $\widetilde Y\subset\cl{S_0}$. Together with $g(\widetilde Y)=Y$, this implies $\widetilde Y\subset\mathcal X$. Hence $\widetilde Y=Y$ and $g(Y)=Y$.
	
	Let $S_1$ be the sector into which $f$ maps $S_0$ locally at $z$. Since $f$ permutes the external rays landing at $z$ by a nontrivial cyclic shift, $S_1\ne S_0$. The local inverse of $f^{p-1}$ fixing $z$ maps $S_0$ into $S_1$ near $z$. As $f^{p-1}(f(Y))=Y\subset\cl{S_0}$, the same argument shows that $f(Y)\subset\cl{S_1}$. Since $\cl{S_0}\cap\cl{S_1}\cap K(f)=\{z\}$, we have $Y\cap f(Y)=\{z\}$.
	
	It follows that $z$ is the only fixed point of $f$ in $Y$. By \ref{A1}, every attracting or parabolic periodic point of $g$ is fixed by $f$. Since $z$ is repelling, $Y$ contains no such point. If $x\in Y\cap F(f)$, then $g^n(x)$ converges to an attracting or parabolic fixed point of $f$. As $Y$ is closed and $g(Y)=Y$, this fixed point belongs to $Y$, a contradiction. Hence $Y\subset J(f)$.
	
	We claim that $g|_Y$ is not one-to-one. In fact, since $Y\subset J(g)$ is a non-singleton full continuum satisfying $g(Y)=Y$ and every fixed point of $g$ in $Y$ is repelling, Theorem~\ref{thm:3.1} implies that there exists a fixed point $a\in Y$ at which not all landing external rays are fixed by $g$. In particular, $a\ne z$. The external rays landing at $a$, together with $a$, divide the plane into sectors. Let $S$ be the sector containing $z$. As in the proof of Lemma~\ref{lem:3.2}, $g$ maps points of $S$ sufficiently close to $a$ into a different sector.
	
	Set $A=Y\cap S\cap g^{-1}(S)$. Since $z\in A$ and $a\notin A$, the connectedness of $Y$ implies that $\partial_Y A\ne\varnothing$. Moreover, $a\notin\cl A$. As $\partial S\cap K(g)=\{a\}$, we have
	\[
	\partial_Y A\subset
	(Y\cap\partial S)\cup(Y\cap g^{-1}(\partial S))
	\subset\{a\}\cup g^{-1}(a).
	\]
	Thus $\varnothing\ne\partial_Y A\subset g^{-1}(a)\setminus\{a\}$. Hence $g|_Y$ is not one-to-one.
	
	By Theorem~\ref{thm:3.2}, $g$ has a polynomial-like restriction $G$ such that $K(G)=Y$. Since $Y\cap f(Y)=\{z\}$, we have $Y\cap Z=\{z\}$. Moreover, $Y\subsetneq K(f)$ because $Y$ is not a singleton and $f(K(f))=K(f)$.
\end{proof}

\subsection{Wandering ends}\label{sub:3.2}

We divide wandering ends into two classes according to whether they satisfy the bounded degree condition defined below.

A wandering end $E$ satisfies the \textbf{bounded degree condition} if there exist a fixed puzzle piece $P_{N_0}$ of depth $N_0$, integers $t_j\to\infty$ and a constant $\Delta<\infty$ such that for every $j$,
\begin{equation}\label{eq:3.1}
	\begin{gathered}
		P_{N_0+t_j}(E)=\Comp_E f^{-t_j}(P_{N_0}),\qquad
		f^{t_j}:P_{N_0+t_j}(E)\longrightarrow P_{N_0}\ \text{is proper,}\\
		\text{and}\quad \deg(f^{t_j}|_{P_{N_0+t_j}(E)})\le\Delta.
	\end{gathered}
\end{equation}

By the following lemma of Zeng, $E$ is a singleton if there exists a Jordan disk $U\Subset P_{N_0}$ such that $f^{t_j}(E)\subset U$ for infinitely many $j$.

\begin{lemma}[{\cite[Lemma~3.3]{b33}}]\label{lem:3.4} Let $X\subset J(f)$ be a full continuum and let $U\Subset V$ be bounded Jordan disks. Suppose that $t_j\to\infty$, that $f^{t_j}(X)\subset U$, and that the component $D_j$ of $f^{-t_j}(V)$ containing $X$ maps properly onto $V$ with uniformly bounded degree. Then $X$ is a singleton.
\end{lemma}

When the images $f^{t_j}(E)$ approach $\partial P_{N_0}$, we use the following lemma to obtain the compact containment required in Lemma~\ref{lem:3.4}. The proof follows the argument of \cite[Lemma~3.5]{b14}.

\begin{lemma}\label{lem:3.5}
Let $z\in Z$ be a repelling or parabolic fixed point such that $e(z)=\{z\}$. For every sufficiently large $N$, there exists $M>N$ with the following property. For any primitive end $E$ satisfying $z\in\partial P_M(E)$, there exist an integer $s\ge0$, a depth-$N$ puzzle piece $P_N$ and a depth-$(M+1)$ puzzle piece $Q\Subset P_N$ such that
\[
f^s(E)\subset Q\quad\text{and}\quad
f^s:P_{N+s}(E)\longrightarrow P_N\ \text{is conformal and onto.}
\]
\end{lemma}

\begin{proof}
	As $\bigcap_{n\ge0}Y_n(z)=e(z)=\{z\}$ and $f'(z)\ne0$, we can choose $N$ sufficiently large that $f$ is univalent on a neighborhood of $Y_N(z)$.
	
	By \ref{P6}, the boundary of each depth-$N$ puzzle piece intersects $J(f)$ in a finite set. Since there are only finitely many such pieces and the sets $Y_n(z)$ decrease to $\{z\}$, we can choose $M>N$ such that
	\[
	Y_M(z)\cap\partial P_N\cap J(f)=\{z\}
	\]
	for every depth-$N$ puzzle piece $P_N$ such that $z\in\partial P_N$.
	
	Let $E$ be as in the statement. Choose the largest integer $s\ge0$ such that $z\in\partial P_{M+s}(E)$. Such an $s$ exists since $z\in\partial P_M(E)$ and the sets $Y_n(z)$ decrease to $\{z\}$, whereas $E$ is disjoint from puzzle boundaries. By the maximality of $s$, $z\notin\cl{P_{M+s+1}(E)}$.
	
	Set $P_N=f^s(P_{N+s}(E))$. Since $N<M$, we have $z\in\partial P_{N+s}(E)$. As $f(z)=z$, the closure of each $f^i(P_{N+s}(E))$, $0\le i\le s$, contains $z$ and is contained in $Y_N(z)$. By the choice of $N$, $f^s:P_{N+s}(E)\to P_N$ is a conformal isomorphism that extends homeomorphically to the closures.
	
	Set $Q=f^s(P_{M+s+1}(E))=P_{M+1}(f^s(E))$. Since $f^s$ fixes $z$ and is injective on $\cl{P_{N+s}(E)}$, we have $z\notin\cl Q$. Moreover,
	\[
	Q\subset f^s(P_{M+s}(E))=P_M(f^s(E)).
	\]
	The latter piece has $z$ on its boundary, so $\cl Q\subset Y_M(z)$. By the choice of $M$, we have $\partial Q\cap\partial P_N\cap J(f)=\varnothing$. It follows from \ref{P4} that $Q\Subset P_N$. By construction, $f^s(E)\subset Q$.
\end{proof}

\begin{proposition}\label{prop:3.2}
	Suppose that every preperiodic end is a singleton. Then every wandering end satisfying the bounded degree condition is a singleton.
\end{proposition}

\begin{proof}
	Let $E$ satisfy \eqref{eq:3.1} for a puzzle piece $P_{N_0}$, integers $t_j\to\infty$ and a degree bound $\Delta$. If some Jordan disk $U\Subset P_{N_0}$ contains $f^{t_j}(E)$ for infinitely many $j$, then $E$ is a singleton by Lemma~\ref{lem:3.4}.
	
	Otherwise, passing to a subsequence, we can choose $x_j\in f^{t_j}(E)$ such that
	\[
	x_j\longrightarrow\xi\in\partial P_{N_0}\cap J(f).
	\]
	By \ref{P6}, $\xi\in Z_\infty$. Hence $z=f^b(\xi)\in Z$ for some $b\ge0$. By hypothesis, $e(z)=\{z\}$.
	
	Fix a sufficiently large $N>N_0$ and take $M>N$ as in Lemma~\ref{lem:3.5}. As $f^b(x_j)\to z$ and there are only finitely many puzzle pieces of depth $M$, we have $z\in\partial P_M(f^{t_j+b}(E))$ for all sufficiently large $j$.
	
	We apply Lemma~\ref{lem:3.5} to the primitive ends $f^{t_j+b}(E)$. Since there are only finitely many puzzle pieces of depths $N$ and $M+1$, passing to a subsequence, we obtain fixed puzzle pieces $Q\Subset P_N$ and integers $s_j\ge0$ such that $f^{t_j+b+s_j}(E)\subset Q$ and
	\[
	f^{s_j}:P_{N+s_j}(f^{t_j+b}(E))\longrightarrow P_N
	\quad\text{is conformal and onto.}
	\]
	
	Set $n_j=t_j+b+s_j$. Since $N>N_0$ and $n_j\ge t_j$, we have $P_{N+n_j}(E)\subset P_{N_0+t_j}(E)$. By \eqref{eq:3.1}, $f^{t_j}$ has degree at most $\Delta$ on $P_{N+n_j}(E)$. The next $b$ iterates have degree at most $d^b$, where $d=\deg f$, and the last $s_j$ iterates are conformal. Consequently,
	\begin{equation}\label{eq:3.2}
		\deg(f^{n_j}:P_{N+n_j}(E)\longrightarrow P_N)
		\le\Delta d^b.
	\end{equation}
	By construction, $P_{N+n_j}(E)$ is the component of $f^{-n_j}(P_N)$ containing $E$. As $n_j\to\infty$ and $f^{n_j}(E)\subset Q\Subset P_N$, it follows from \eqref{eq:3.2} and Lemma~\ref{lem:3.4} that $E$ is a singleton.
\end{proof}

For wandering ends that do not satisfy the bounded degree condition, we study first returns to a puzzle piece containing a combinatorially recurrent critical end. The next lemma identifies such an end.

\begin{lemma}\label{lem:3.6}
	Suppose that every preperiodic end is a singleton. Let $E$ be a wandering primitive end that does not satisfy the bounded degree condition. Then there exists $c_0\in\Crit(f)$ such that $e(c_0)$ is a wandering primitive end, $E\to e(c_0)$ and $e(c_0)\to e(c_0)$.
\end{lemma}

\begin{proof}
	Suppose, on the contrary, that no wandering primitive critical end $e(c_0)$ satisfies both $E\to e(c_0)$ and $e(c_0)\to e(c_0)$. Set $\kappa=\#(\Crit(f)\cap J(f))$ and $d=\deg f$.
	
	For each $c\in\Crit(f)$, choose a depth $N_c$ as follows.
	\begin{enumerate}[label=(\arabic*),ref=(\arabic*)]
		\item\label{case:3.6.1} If $c\in F(f)$, its orbit eventually enters one of the domains $D_s$ excluded from the puzzle. Fix $N_c$ so that no puzzle piece of depth at least $N_c$ contains $c$.
		
		\item\label{case:3.6.2} If $c\in J(f)\cap Z_\infty$, fix $N_c$ such that $f^{N_c}(c)\in Z$. Then $c\in f^{-n}(\Gamma)$ for all $n\ge N_c$, so no puzzle piece of these depths contains $c$.
		
		\item\label{case:3.6.3} If $c\in J(f)\setminus Z_\infty$ and $e(c)$ is preperiodic, then $e(c)=\{c\}$ by hypothesis, so $c$ is preperiodic. Note that every periodic critical point lies in a superattracting cycle. Since $c\in J(f)$, it cannot be periodic. The positive orbit of $c$ is therefore finite and disjoint from $\{c\}=\bigcap_{n\ge0}\cl{P_n(c)}$. Choose $N_c$ so that $P_{N_c}(c)$ is disjoint from this orbit.
		
		\item\label{case:3.6.4} Suppose that $c\in J(f)\setminus Z_\infty$, $e(c)$ is wandering and $e(c)\nrightarrow e(c)$. Since each $f^s(e(c))$ is connected and disjoint from the puzzle boundaries, some $P_n(c)$ contains $f^s(c)$ for only finitely many $s\ge1$. If $f^s(c)\in e(c)$ for some $s\ge1$, then $f^s(c)\in f^s(e(c))\cap e(c)$, contrary to wandering. As $\bigcap_{n\ge0}\cl{P_n(c)}=e(c)$, we can choose $N_c\ge n$ such that $f^s(c)\notin P_{N_c}(c)$ for every $s\ge1$.
		
		\item\label{case:3.6.5} If $c\in J(f)\setminus Z_\infty$, $e(c)$ is wandering and $e(c)\to e(c)$, then $E\nrightarrow e(c)$ by assumption. Fix $N_c$ so that $f^s(E)\subset P_{N_c}(c)$ for only finitely many $s\ge0$.
	\end{enumerate}
	
	Set $N=\max(\{1\}\cup\{N_c\mid c\in\Crit(f)\})$. For every critical point $c$ in case \ref{case:3.6.3} or \ref{case:3.6.4}, we have $f^s(c)\notin P_N(c)$ for all $s\ge1$. Let $M$ be the number of integers $j\ge0$ such that $f^j(E)\subset P_N(c)$ for some critical point $c$ in case \ref{case:3.6.5}. Since $\Crit(f)$ is finite, we have $M<\infty$.
	
	Fix $t\ge1$. Then
	\[
	\deg\bigl(f^t|_{P_{N+t}(E)}\bigr)=
	\prod_{j=0}^{t-1}\deg\bigl(f|_{P_{N+t-j}(f^j(E))}\bigr).
	\]
	Each piece $P_{N+t-j}(f^j(E))$ contains $f^j(E)$ and has depth at least $N$, so it contains no critical point in case \ref{case:3.6.1} or \ref{case:3.6.2}. If it contains a critical point $c$ in case \ref{case:3.6.5}, then $f^j(E)\subset P_N(c)$. Thus there are at most $M$ such indices $j$.
	
	Suppose that a critical point $c$ in case \ref{case:3.6.3} or \ref{case:3.6.4} belongs to the pieces at times $0\le j<k<t$. Then
	\[
	f^{k-j}(c)\in P_{N+t-k}(f^k(E))=P_{N+t-k}(c)\subset P_N(c),
	\]
	contrary to the choice of $N$. Thus each such critical point occurs in at most one piece.
	
	By the Riemann--Hurwitz formula, a proper map between Jordan disks has degree one if it has no critical points. Therefore at most $\kappa+M$ factors in the product exceed one. Each factor is at most $d$, so $\deg\bigl(f^t|_{P_{N+t}(E)}\bigr)\le d^{\kappa+M}$. As there are finitely many depth-$N$ pieces, we can choose $t_j\to\infty$ so that $P_N(f^{t_j}(E))$ is independent of $j$. Hence $E$ satisfies the bounded degree condition, a contradiction.
\end{proof}

Let $P$ be a puzzle piece. Suppose that $f^t(x)\in P$ for some $t\ge1$. Set $r=\min\{t\ge1\mid f^t(x)\in P\}$ and $W=\Comp_x f^{-r}(P)$. If $x\notin P$, we call $r$ the \textbf{first entry time} of $x$ into $P$ and $W$ its first entry domain. If $x\in P$, we call $r$ the \textbf{first return time} of $x$ to $P$ and $W$ its first return domain.

The pieces $f^i(W)$, $0\le i<r$, are pairwise disjoint. Indeed, if $f^i(W)$ intersects $f^j(W)$ for $0\le i<j<r$, then $f^i(W)\subset f^j(W)$ by \ref{P3}. Thus $f^{r-j+i}(x)\in P$, contrary to the choice of $r$. Hence the Riemann--Hurwitz formula implies that $\deg(f^r|_W)\le L_0:=\prod_{c\in\Crit(f)}\deg_c f$.

\begin{lemma}\label{lem:3.8}
	Let $E$ be a wandering primitive end that does not satisfy the bounded degree condition. Fix $x\in E$ and a puzzle piece $P$. For each $\Delta<\infty$, there are only finitely many pullbacks $W$ of $P$ such that
	\[
	W\cap\orb_f(x)\ne\varnothing,\qquad
	f^k:W\longrightarrow P\quad\text{is proper of degree at most }
	\Delta
	\]
	for some $k\ge1$.
	
	In particular, the orbit of $E$ visits only finitely many first return domains of $P$. If it visits $P$ infinitely often, the gaps between successive visits are bounded.
\end{lemma}

\begin{proof}
Let $W$ be such a pullback. Set $\ell=\min\{t\ge0\mid f^t(x)\in W\}$ and $V=\Comp_x f^{-\ell}(W)$. If $\ell=0$, then $V=W$ and $f^\ell|_V$ is the identity. If $\ell>0$, then $\ell$ is the first entry time of $x$ into $W$. In either case, $\deg(f^\ell|_V)\le L_0$. Hence $\deg(f^{\ell+k}:V\longrightarrow P)\le L_0\Delta$. Suppose that there are infinitely many such $W$. Then the integers $k$ are unbounded. Since $V=\Comp_E f^{-(\ell+k)}(P)$, we conclude that $E$ satisfies the bounded degree condition, a contradiction.

Let $W$ be a first return domain of $P$ and let $r$ be its return time. Then $\deg(f^r|_W)\le L_0$. Taking $\Delta=L_0$ in the first assertion, we see that $\orb_f(x)$ intersects only finitely many such domains. Since $f^j(E)$ is connected and disjoint from puzzle boundaries, $f^j(E)\subset W$ if and only if $f^j(x)\in W$. If the orbit of $E$ visits $P$ infinitely often, each gap between successive visits is one of these finitely many return times.
\end{proof}

A puzzle piece $Q$ is \textbf{strictly nice} if $f^k(\partial Q)\cap\cl Q=\varnothing$ for every $k\ge1$.

\begin{lemma}\label{lem:3.9}
	Let $c_0\in\Crit(f)$ and suppose that $e(c_0)$ is a combinatorially recurrent wandering primitive end. There exist strictly nice puzzle pieces $Q$ of arbitrarily large depth containing $c_0$ such that $\partial Q\cap\orb_f(c)=\varnothing$ for every $c\in\Crit(f)$. Moreover, the first return domains of $Q$ are compactly contained in $Q$ and have pairwise disjoint closures.
\end{lemma}

\begin{proof}
Every critical point in $Z_\infty$ has a finite orbit that eventually enters $Z$. By \ref{A1} and the absence of irrationally indifferent cycles, the orbit of every critical point in $F(f)$ converges to an attracting or parabolic fixed point. Since every parabolic fixed point belongs to $Z$, we have $\cl{\orb_f(c)}\subset F(f)\cup Z_\infty$ for every $c\in\Crit(f)\cap(F(f)\cup Z_\infty)$. On the other hand, $e(c_0)\subset J(f)\setminus Z_\infty$ because $e(c_0)$ is primitive. As the sets $\cl{P_n(c_0)}$ decrease to $e(c_0)$ and $f$ has only finitely many critical points, it follows by compactness that we can choose $n_0\ge0$ such that
\[
 \cl{P_{n_0}(c_0)}\cap
 \Bigl(Z\cup\bigcup\{\cl{\orb_f(c)}\mid c\in\Crit(f)\cap
 (F(f)\cup Z_\infty)\}\Bigr)=\varnothing.
\]
	
	For each $n\ge n_0$, let $r_n$ be the first return time of $c_0$ to $P_n(c_0)$. Since $e(c_0)$ is combinatorially recurrent, $r_n$ is finite. Moreover, $r_n\to\infty$. Otherwise, $r_n=r$ for infinitely many $n$ and some $r\ge1$. By nesting, $f^r(c_0)\in\bigcap_{n\ge0}\cl{P_n(c_0)}=e(c_0)$, contrary to the assumption that $e(c_0)$ is wandering.
	
Set $Z_*=\partial P_{n_0}(c_0)\cap J(f)$. By \ref{P6} and the choice of $n_0$, $Z_*$ is a finite subset of $Z_\infty\setminus Z$. Every point of $Z_*$ eventually enters $Z$, and $f$ fixes every point of $Z$. Since $Z_*$ is finite, there exists $t_*\ge1$ such that $f^t(Z_*)\subset Z$ for all $t\ge t_*$. In particular,
\[
 f^t(Z_*)\cap Z_*=\varnothing\qquad\text{for all }t\ge t_*.
\]

By combinatorial recurrence, there are arbitrarily large $n>n_0$ such that $f^{n-n_0}(c_0)\in P_{n_0}(c_0)$. As $r_n\to\infty$, we can choose such an $n$ so that $r_n\ge t_*$. We claim that $P_{n+r_n}(c_0)\Subset P_n(c_0)$. Otherwise, by \ref{P4}, there exists $z\in\partial P_{n+r_n}(c_0)\cap\partial P_n(c_0)\cap J(f)$. Since $f^{r_n}$ maps $P_{n+r_n}(c_0)$ properly onto $P_n(c_0)$, both $z$ and $f^{r_n}(z)$ belong to $\partial P_n(c_0)\cap J(f)$. By the choice of $n$, $f^{n-n_0}$ maps $P_n(c_0)$ properly onto $P_{n_0}(c_0)$. Thus $y=f^{n-n_0}(z)$ and $f^{r_n}(y)=f^{n-n_0}(f^{r_n}(z))$ both belong to $Z_*$. This contradicts $f^{r_n}(Z_*)\cap Z_*=\varnothing$ for $r_n\ge t_*$.
	
	Set $Q=P_{n+r_n}(c_0)$. For $1\le k<r_n$, the first return property implies $f^k(Q)\cap P_n(c_0)=\varnothing$. Since $P_n(c_0)$ is open, $f^k(\cl Q)\cap P_n(c_0)=\varnothing$. For $k\ge r_n$, we have $f^k(\partial Q)\cap P_n(c_0)=\varnothing$ by $f^{r_n}(\partial Q)\subset\partial P_n(c_0)$ and \ref{P5}. As $\cl Q\subset P_n(c_0)$, the piece $Q$ is strictly nice.
	
	By the choice of $n_0$, $\partial Q$ is disjoint from the orbit of every critical point in $ F(f)\cup Z_\infty$. The orbit of every other critical point lies in $J(f)\setminus Z_\infty$ and is therefore disjoint from $\partial Q$ by \ref{P6}.

Let $D$ be a first return domain of $Q$ and let $r$ be its return time. Since $f^r:D\to Q$ is proper, $f^r(\partial D)\subset\partial Q$. If $x\in\partial D\cap\partial Q$, then $f^r(x)\in\partial Q$, contrary to the strict niceness of $Q$. Hence $D\Subset Q$.

Let $D_1$ and $D_2$ be first return domains of $Q$ and let $k_1\le k_2$ be their return times. Suppose that $x\in\partial D_1\cap\partial D_2$. Then $f^{k_1}(x),f^{k_2}(x)\in\partial Q$. If $k_1<k_2$, then $f^{k_2-k_1}(\partial Q)\cap\partial Q\ne\varnothing$, again contrary to the strict niceness of $Q$. Thus $k_1=k_2$. Denote their common value by $r$.

Set $y=f^r(x)$. Since $\partial Q$ is disjoint from every critical orbit, $y$ is not a critical value of $f^r$. Let $\psi$ be the local inverse of $f^r$ at $y$ such that $\psi(y)=x$. Since $Q$ is a Jordan disk, we can choose a neighborhood $V$ of $y$ in the domain of $\psi$ such that $V\cap Q$ is connected. Then $\psi(V\cap Q)=\psi(V)\cap f^{-r}(Q)$ is connected. It intersects both $D_1$ and $D_2$ since $\psi(V)$ is a neighborhood of $x$. As $D_1$ and $D_2$ are components of $f^{-r}(Q)$, we conclude that $D_1=D_2$.
\end{proof}

Let $Q$ be as in Lemma~\ref{lem:3.9}. Choose finitely many distinct first return domains $D_1,\ldots,D_k$ of $Q$, and let $k_i$ be the return time of $D_i$. Then
\[
T:\mathcal D=\bigcup_{i=1}^k D_i\longrightarrow Q,\qquad
T|_{D_i}=f^{k_i}|_{D_i},
\]
is a generalized polynomial-like map of finite type in the sense of~\cite[\S3.5]{L}. Its nonescaping set is $K(T)=\{z\in\mathcal D\mid T^n(z)\in\mathcal D \text{ for all }n\ge0\}$.

We call the components of $T^{-n}(Q)$ the \textbf{puzzle pieces of $T$ of depth $n$}. For $z\in K(T)$, denote the piece containing $z$ by $P_n^T(z)$. Let $N$ be the depth of $Q$. Since each branch of $T$ is a restriction of an iterate of $f$, it follows by induction that each puzzle piece of $T$ of depth $n$ is a puzzle piece of $f$ whose depth is $N$ plus the sum of the first $n$ successive return times.

\begin{proposition}\label{prop:3.3}
	Suppose that every preperiodic end is a singleton. Then every wandering end that does not satisfy the bounded degree condition is a singleton.
\end{proposition}
\begin{proof}
	Let $E$ be such an end. By Lemma~\ref{lem:3.6}, there exists $c_0\in\Crit(f)$ such that $e(c_0)$ is a combinatorially recurrent wandering primitive end and $E\to e(c_0)$. Choose a strictly nice puzzle piece $Q\ni c_0$ as in Lemma~\ref{lem:3.9} and let $N$ be its depth.
	
	Fix $x\in E$. Since $E\to e(c_0)$, the orbit of $x$ visits $Q$ infinitely often. Denote the successive visit times by $0\le t_0<t_1<\cdots$ and set $x_j=f^{t_j}(x)$ and $E_j=f^{t_j}(E)$. By Lemma~\ref{lem:3.8}, the points $x_j$ lie in finitely many first return domains $D_1,\ldots,D_k$ of $Q$. Let $k_i$ be the return time of $D_i$. If $x_j\in D_i$, then $t_{j+1}-t_j=k_i$. Let $T$ be the restriction of the first return map to $\bigcup_{i=1}^k D_i$. Then $T$ is a generalized polynomial-like map of finite type.
	
	Since $E_j$ is connected and disjoint from puzzle boundaries, it lies in the same return domain as $x_j$. Hence $T(E_j)=E_{j+1}$ and $E_j\subset K(T)$. Let $C_j$ be the component of $K(T)$ containing $x_j$. By connectedness, $E_j\subset C_j$ and $C_j\subset P_n^T(x_j)$ for every $n\ge0$. It follows that
	\[
	E_j\subset C_j
	\subset\bigcap_{n\ge0}\cl{P_n^T(x_j)}
	=\bigcap_{n\ge0}\cl{P_{N+t_{j+n}-t_j}(x_j)}
	=e(x_j)=E_j.
	\]
	The second equality follows from nesting and $t_{j+n}-t_j\to\infty$. Thus $C_j=E_j$. Since $E$ is wandering, the components $E_j$ are pairwise distinct.
	
	By Lyubich's generalized straightening theorem~\cite[\S3.5]{L}, $T$ is hybrid equivalent to a polynomial $p$. The conjugacy maps $K(T)$ onto $K(p)$. Since $K(p)$ has infinitely many components, $\deg p\ge2$. The image of $E_0$ is a wandering component of $K(p)$. Then this component is a singleton by the Main Theorem of Qiu and Yin~\cite{QY}. Hence $E_0=f^{t_0}(E)$ is a singleton. Since $f^{t_0}$ is finite-to-one and $E$ is connected, $E$ is a singleton.
\end{proof}
\begin{proof}[Proof of Proposition~\ref{prop:3.1}]
	Suppose that a periodic primitive end $E$ is not a singleton. By Lemma~\ref{lem:3.1}, there exists a polynomial-like restriction $G$ of an iterate of $f$ such that $K(G)=E\subset J(f)$ and $K(G)\cap Z=\varnothing$. Since $Z\ne\varnothing$, we have $K(G)\subsetneq K(f)$. By hypothesis, $K(G)\cap Z\ne\varnothing$, a contradiction.
	
	Let $z\in Z$. If $f$ fixes every external ray landing at $z$, then $e(z)=\{z\}$ by Lemma~\ref{lem:3.2}. Otherwise, $z$ is repelling and all external rays landing at $z$ have a common period $p\ge2$ by Subsection~\ref{sub:3.1}. Suppose that $e(z)$ is not a singleton. By Lemma~\ref{lem:3.3}, $f^p$ has a polynomial-like restriction $G$ such that $K(G)$ is connected, $K(G)\subset J(f)$, $K(G)\subsetneq K(f)$ and $K(G)\cap Z=\{z\}$. By hypothesis, $f$ fixes every external ray landing at $z$, contrary to $p\ge2$.
	
	By Lemma~\ref{lem:2.1}, every preperiodic end maps onto a singleton under some iterate of $f$. Since $f$ is finite-to-one and each end is connected, every preperiodic end is a singleton. Finally, every wandering primitive end is a singleton by Propositions~\ref{prop:3.2} and~\ref{prop:3.3}.
\end{proof}

We conclude this section by observing that if every end is a singleton, then for any sequence $P_n\in\mathcal P_n$ with $P_{n+1}\subset P_n$ for every $n\ge0$, we have
\begin{equation}\label{eq:3.3}
 \diam P_n\longrightarrow0\quad\text{as }n\to\infty.
\end{equation}
Indeed, set $X=\bigcap_{n\ge0}\cl{P_n}$. By \ref{P1}, $X$ is a continuum. By \ref{P2}, $f^n(X)$ lies in the closure of the depth-zero piece $f^n(P_n)$ for every $n\ge0$. Every point of $B_\infty$ eventually lies outside the equipotential $\mathcal E$, and every point in a bounded Fatou component eventually enters one of the domains $D_s$. Neither the exterior of $\mathcal E$ nor any $D_s$ intersects the closure of a depth-zero piece. Hence $X\subset J(f)$. Take $x\in X$. If $x\notin Z_\infty$, then $x$ belongs to no satellite end, as each such end is a singleton in $Z_\infty$. Thus $P_n=P_n(x)$ for every $n$, and $X=e(x)$. If $x\in Z_\infty$, then $\cl{P_n}\subset Y_n(x)$ for every $n$, so $X\subset e(x)$. As all ends are singletons, $X=\{x\}$. This proves \eqref{eq:3.3}.

\section{Renormalization and local connectivity}\label{sec:4}

\subsection{Polynomial-like restrictions}\label{sub:4.1}
In this subsection, we assume only that $K(f)$ is connected. A polynomial-like restriction in Proposition~\ref{prop:3.1} need not be a renormalization in the sense of Definition~\ref{def:1.1}. We show that some forward image of its filled Julia set contains the filled Julia set of a renormalization of $f$ (Proposition~\ref{prop:4.1}).

\begin{lemma}\label{lem:4.1}
Let $G=f^q|_U:U\to V$ be a polynomial-like map of degree $\nu\ge 2$ with connected filled Julia set $K_0=K(G)$. Set $U'=U\cap f^{-q}(U)$. For every $0\le i<q$, the restriction $f^q:f^i(U')\to f^i(U)$ is polynomial-like of degree $\nu$ and has filled Julia set $f^i(K_0)$. Moreover, if $K_0\subsetneq K(f)$, then $f^i(K_0)\subsetneq K(f)$.
\end{lemma}

\begin{proof}
By properness, $G$ maps each component of $G^{-1}(U)$ onto $U$. As $G^{-1}(K_0)=K_0$, each component intersects $K_0$. The connectedness of $K_0$ therefore implies that $U'=G^{-1}(U)$ is connected. All critical points of $G$ lie in $K_0\subset U'$. The Riemann--Hurwitz formula applied to $G:U'\to U$ now shows that $U'$ is a disk. Moreover, $U\Subset V$ and $G$ is proper, so $U'\Subset U$.

Fix $0\le i<q$. The factorization $G=f^{q-i}\circ f^i|_U$ shows that
\[
 f^i:U\longrightarrow f^i(U) \quad\text{and}\quad
 f^{q-i}:f^i(U)\longrightarrow V
\]
are proper. By the definition of $U'$,
\[
 f^i(U')=\{y\in f^i(U)\mid f^{q-i}(y)\in U\}.
\]
Thus $f^{q-i}:f^i(U')\to U$ is proper and has the same degree as $f^{q-i}:f^i(U)\to V$. Since $G:U'\to U$ is proper, so is $f^i:U'\to f^i(U')$. As $U$ and $U'$ are disks, the Riemann--Hurwitz formula shows that $f^i(U)$ and $f^i(U')$ are disks. Moreover, $f^i(U')\Subset f^i(U)$. The degrees of $f^{q-i}:f^i(U')\to U$ and $f^i:U\to f^i(U)$ therefore multiply to $\deg G=\nu$. Their composition $f^q:f^i(U')\to f^i(U)$ is proper of degree $\nu$.

Since $f^q(K_0)=K_0$, we have $f^i(K_0)\subset K(f^q|_{f^i(U')})$. Conversely, let $y\in K(f^q|_{f^i(U')})$. Each iterate $f^{nq}(y)$, $n\ge 0$, lies in $f^i(U')$, so $f^{nq}(f^{q-i}(y))\in U$. Thus $f^{q-i}(y)\in K_0$. Choose $x\in U$ with $f^i(x)=y$. Then $G(x)=f^{q-i}(y)\in K_0$, so $x\in K_0$ and $y\in f^i(K_0)$. This proves that $K(f^q|_{f^i(U')})=f^i(K_0)$.

Finally, if $f^i(K_0)=K(f)$, then
\[
 K_0=f^q(K_0)=f^{q-i}(f^i(K_0))=f^{q-i}(K(f))=K(f),
\]
which proves the last assertion.
\end{proof}

We use the following version of Inou~\cite[Lemma~2.10]{Inou2002} (see also McMullen~\cite[Theorem~5.11]{b22}).

\begin{lemma}\label{lem:4.2}
	Let $G_j:U_j\to V_j$, $j=1,2$, be polynomial-like maps of degrees $\nu_j$ that agree on $U_1\cap U_2$. Denote their common restriction by $G$ and set $K_j=K(G_j)$. Suppose that $X=K_1\cap K_2$ is nonempty and connected. Let $D$ be the component of $U_1\cap U_2$ containing $X$. Then $D$ and $G(D)$ are topological disks, $D\Subset G(D)$, and $G_*=G|_D:D\to G(D)$ is proper of degree $\nu\le\min\{\nu_1,\nu_2\}$. Its nonescaping set is $X$. If $\nu=\nu_j$, then $X=K_j$. In particular, if $D$ contains a critical point of $G$, then $G_*$ has degree at least two and is \mbox{polynomial-like}.
\end{lemma}

\begin{proof}
	For every compact set $C\subset V_1\cap V_2$, we have
	\[
	G_*^{-1}(C)=D\cap G_1^{-1}(C)\cap G_2^{-1}(C).
	\]
	Since each $G_j$ is proper and $D$ is relatively closed in $U_1\cap U_2$, the set $G_*^{-1}(C)$ is compact. Thus $G:D\to V_1\cap V_2$ is proper, and $G(D)$ is a component of $V_1\cap V_2$. Every component of the intersection of two simply connected plane domains is simply connected. Hence both $D$ and $G(D)$ are topological disks.
	
	Since $G_j(K_j)=K_j$ for $j=1,2$, we have $G(X)\subset X$. In particular, $D\cap G(D)$ contains the nonempty set $G(X)$. As $\cl D$ is a connected subset of $V_1\cap V_2$ that intersects $G(D)$, we obtain $D\Subset G(D)$.
	
	Every preimage of a point in $G(D)$ under $G_*$ is also a preimage under each $G_j$. Counting preimages with multiplicity, we obtain $\nu\le\min\{\nu_1,\nu_2\}$. Since $D\subset U_1\cap U_2$, the nonescaping set of $G_*$ is contained in $X$. The reverse inclusion follows from $G(X)\subset X\subset D$.
	
	Suppose that $\nu=\nu_j$ for some $j\in\{1,2\}$. Then $\nu\ge2$, so $G_*$ is polynomial-like and $K(G_*)=X$. Since $G_*$ and $G_j$ have the same degree, every preimage under $G_j$ of a point in $X$ belongs to $D$. Hence $G_j^{-1}(X)=G_*^{-1}(X)=X$.
	
	Let $\chi$ straighten $G_j$ to a polynomial $p$~\cite{b12}. Then $\chi(K_j)=K(p)$ and $p^{-1}(\chi(X))=\chi(X)$. Since $\chi(X)$ contains at least two points, Montel's theorem implies that $J(p)\subset\chi(X)$. Consequently, $\partial K_j=J(G_j)\subset X$. As $X$ is full, we conclude that $K_j=X$.
\end{proof}

The following lemma is due to Inou~\cite[Lemma~2.11]{Inou2002} (see also McMullen~\cite[Theorem~6.13]{b22}).

\begin{lemma}\label{lem:4.3}
Let $f$ have connected filled Julia set, and let $G=f^q|_U:U\to V$ be polynomial-like with connected filled Julia set $K_0$. Then $\partial K_0\subset J(f)$. Moreover, for every continuum $X\subset K(f)$, the intersection $X\cap K_0$ is either empty or connected.
\end{lemma}

\begin{lemma}\label{lem:4.4}
Let $K_0$ be the connected filled Julia set of a polynomial-like map $f^q|_U:U\to V$. Suppose $p\mid q$ and $f^p(K_0)=K_0$. Then there are Jordan disks $U_p\Subset V_p$ such that $U_p=\Comp_{K_0}f^{-p}(V_p)$ and the restriction $G_p=f^p|_{U_p}:U_p\to V_p$ is polynomial-like with $K(G_p)=K_0$.
\end{lemma}

\begin{proof}
Set $g=f^p$. Then $K_0$ is a non-singleton full continuum. We may assume that $U$ and $V$ are Jordan disks by shrinking them without changing $K_0$.

By Theorem~\ref{thm:3.2}, $K_0$ satisfies condition~(ii) for $f^q$. Since $g(K_0)=K_0$ and $f^q=g^{q/p}$, we have $K_0\subset g^{-1}(K_0)\subset f^{-q}(K_0)$. Thus $K_0$ is a component of $g^{-1}(K_0)$. Since $g^{q/p}|_{K_0}=f^q|_{K_0}$ is not one-to-one, neither is $g|_{K_0}$. Notice that $g$ and $f^q$ have the same attracting and parabolic periodic points and the same corresponding Fatou components. Hence condition~(ii) also holds for $g$.

By Theorem~\ref{thm:3.2}, there are bounded Jordan disks $U_p\Subset V_p$ such that $G_p=g|_{U_p}:U_p\to V_p$ is polynomial-like and $K(G_p)=K_0$. By properness, $U_p=\Comp_{K_0}g^{-1}(V_p)$.
\end{proof}

\begin{proposition}\label{prop:4.1}
Let $f$ have connected filled Julia set. Suppose that $G=f^N|_U:U\to V$ is polynomial-like with connected filled Julia set $L\subsetneq K(f)$. Then $f$ has a renormalization $G_*$ in the sense of Definition~\ref{def:1.1} such that
\[
 K(G_*)\subset f^i(L)\quad\text{for some }0\le i<N.
\]
\end{proposition}

\newcounter{claimfour}
\begin{proof}
Consider all polynomial-like restrictions of iterates of $f$ whose filled Julia sets are connected and contained in one of $L,f(L),\ldots,f^{N-1}(L)$. This family contains $G$. By Lemma~\ref{lem:4.1}, each of these filled Julia sets is a proper subset of $K(f)$. Choose the smallest $q\ge 1$ for which the family contains a restriction of $f^q$. Among these restrictions, choose $G_0=f^q|_{U_0}:U_0\to V_0$ of smallest degree $\nu\ge 2$. Set $K_0=K(G_0)$ and $K_i=f^i(K_0)$ for $0\le i<q$.

By Lemma~\ref{lem:4.1}, each $K_i$ is the connected filled Julia set of a degree-$\nu$ restriction of $f^q$. The identity $f^N(L)=L$ implies that all these restrictions belong to the chosen family. As $G_0$ has a critical point in $K_0$, the chain rule implies that some $K_i$ contains a critical point of $f$. Replacing $G_0$ by the corresponding cyclic restriction and reindexing the $K_i$, we may assume that $K_0\cap\Crit(f)\ne\varnothing$.

\smallskip\noindent
\refstepcounter{claimfour}\label{claim:4.1.1}%
\emph{Claim \theclaimfour.}\enspace The sets $K_0,\ldots,K_{q-1}$ are pairwise distinct. Indeed, if $K_i=K_j$ for $0\le i<j<q$, applying $f^{q-i}$ yields $f^{j-i}(K_0)=K_0$. The smallest period $p$ of $K_0$ then divides $q$ and satisfies $1\le p<q$. By Lemma~\ref{lem:4.4}, $f^p$ has a polynomial-like restriction with filled Julia set $K_0$. This restriction belongs to the same family, contrary to the choice of $q$.

\smallskip\noindent
\refstepcounter{claimfour}\label{claim:4.1.2}%
\emph{Claim \theclaimfour.}
\[
 K_i\cap K_j\cap\Crit(f)=\varnothing\quad\text{for each }0\le i<j<q.
\]
Suppose otherwise, and choose $c\in K_i\cap K_j\cap\Crit(f)$. By Lemma~\ref{lem:4.3}, $X=K_i\cap K_j$ is connected. Set $U'=U_0\cap f^{-q}(U_0)$. For $s=i,j$, set $A_s=f^s(U')$ and $B_s=f^s(U_0)$. By Lemma~\ref{lem:4.1}, $f^q:A_s\to B_s$ is polynomial-like of degree $\nu$ with filled Julia set $K_s$.

Let $D$ be the component of $A_i\cap A_j$ containing $X$. Since $c\in D$ is a critical point of $f^q$, Lemma~\ref{lem:4.2} implies that $f^q|_D:D\to f^q(D)$ is polynomial-like with filled Julia set $X$ and degree at most $\nu$. As $X$ is connected and $X\subset K_i$, this restriction belongs to the chosen family. Its degree is therefore $\nu$ by minimality. By the equality case of Lemma~\ref{lem:4.2}, $X=K_i=K_j$, contrary to $K_i\ne K_j$. This proves Claim~\ref{claim:4.1.2}.

We now construct a smaller domain satisfying condition~(ii) of Definition~\ref{def:1.1}. Set $D_0=V_0$, $D_1=U_0$ and $D_{j+1}=U_0\cap f^{-q}(D_j)$ for $j\ge 1$. The sets $D_j$ are nested, so $D_{j+1}=D_j\cap f^{-q}(D_j)$ for $j\ge 1$. Applying Lemma~\ref{lem:4.1} with $i=0$ inductively, we see that each $D_j$ is a topological disk, $D_{j+1}\Subset D_j$, and $f^q:D_{j+1}\to D_j$ is polynomial-like of degree $\nu$ with filled Julia set $K_0$. By definition, $\bigcap_{j\ge 0}D_j=K_0$. As $D_{j+1}\Subset D_j$, compactness implies that
\[
 \bigcap_{j\ge 1}f^i(D_j)=f^i(K_0)\quad\text{for each }1\le i\le q.
\]
Since $f^q(K_0)=K_0$, the sets $f(K_0),\ldots,f^q(K_0)$ are a cyclic permutation of $K_0,\ldots,K_{q-1}$. By Claim~\ref{claim:4.1.2}, each critical point of $f$ belongs to at most one of them. The set $\Crit(f)$ is finite. Thus, for all sufficiently large $j$, each critical point belongs to at most one of $f(D_{j+1}),\ldots,f^q(D_{j+1})$, as required in condition~(ii).

Condition~(iii) holds if $q>1$. Suppose that $q=1$ and $\Crit(f)\subset K_0$. Then all critical points of $f$ lie in $U_0$, and the Riemann--Hurwitz formula implies $\deg G_0=\deg f$. Choose a sufficiently large disk $D_\rho$ containing $V_0$ such that $f^{-1}(D_\rho)\Subset D_\rho$. The polynomial-like maps
\[
 G_0:U_0\longrightarrow V_0 \qquad\text{and}\qquad
 f:f^{-1}(D_\rho)\longrightarrow D_\rho
\]
have the same degree, and the second has filled Julia set $K(f)$. Since $K_0\subset K(f)$, the intersection of their filled Julia sets is $K_0$, which is connected. Moreover, $U_0\subset f^{-1}(D_\rho)$. Thus Lemma~\ref{lem:4.2} applied to $D=U_0$ implies $K_0=K(f)$, a contradiction. Hence $\Crit(f)\not\subset K_0$. Increasing $j$ if necessary, we obtain $\Crit(f)\not\subset D_{j+1}$, which proves condition~(iii) for $q=1$.

Finally, choose $c\in K_0\cap\Crit(f)$. As $c\in D_{j+1}$ and $K(f^q|_{D_{j+1}})=K_0$ is connected, condition~(i) holds. Therefore $G_*=f^q|_{D_{j+1}}:D_{j+1}\to D_j$ is a renormalization of $f$ about $c$ in the sense of Definition~\ref{def:1.1}. By our choice of $G_0$, we have $K(G_*)=K_0\subset f^i(L)$ for some $0\le i<N$.
\end{proof}

\subsection{Local connectivity}\label{sub:4.2}

We now prove Theorem~\ref{thm:1.1}. We first show that $J(f)$ is locally connected if every end is a singleton. We then verify the hypothesis of Proposition~\ref{prop:3.1} for a suitable iterate of $f$.

Let $f$ and its puzzle be as in Section~\ref{sec:2}. Since $K(f)$ is connected, the inverse B\"ottcher map $\Phi_f^{-1}:\Chat\setminus\cl{\D}\to B_\infty\cup\{\infty\}$ is conformal and fixes $\infty$. For $\theta\in\T$ and $\varepsilon>0$, set
\[
 \Omega_\varepsilon(\theta)=
 \{\rho e^{2\pi i\alpha}\mid 1<\rho<1+\varepsilon
 \text{ and }\dist_{\T}(\alpha,\theta)<\varepsilon\},
\]
where $\dist_{\T}$ denotes the usual distance on $\T$. The prime-end impression corresponding to $e^{2\pi i\theta}$ is
\[
 I(\theta)=\bigcap_{\varepsilon>0}
 \cl{\Phi_f^{-1}(\Omega_\varepsilon(\theta))}.
\]
It is a continuum in $J(f)$~\cite{b28}.

\begin{lemma}\label{lem:4.5}
If every puzzle end is a singleton, then $J(f)$ is locally connected.
\end{lemma}

\begin{proof}
For each $n\ge 0$, let $\Theta_n=\{\alpha\in\T\mid d^n\alpha\in\Theta\}$ and set $\Theta_\infty=\bigcup_{n\ge 0}\Theta_n$. Fix $n$ and let $A\subset\T$ be any nonempty open interval disjoint from the finite set $\Theta_n$. For $\alpha\in A$, the part of $R_f(\alpha)$ in the bounded component of $\C\setminus f^{-n}(\mathcal E)$ lies in the same component $C$ of $\C\setminus f^{-n}(\Gamma)$.

We claim that $C\cap J(f)\ne\varnothing$. In fact, for each $\alpha\in A$, define
\[
 X_\alpha=\bigcap_{0<\delta<\delta_0}
 \cl{\{\Phi_f^{-1}(\rho e^{2\pi i\alpha})\mid 1<\rho<1+\delta\}},
\]
where $\delta_0>0$ is sufficiently small. Then $X_\alpha$ is a continuum. The Green potential tends to zero as $\rho\to 1$, so $X_\alpha\subset J(f)$. Assume by contradiction that $C\cap J(f)=\varnothing$. Since $X_\alpha\subset\cl{C}$, we obtain that $X_\alpha\subset\partial C\cap J(f)\subset Z_n$. Since $Z_n$ is finite and $X_\alpha$ is connected, $X_\alpha$ is a single point of $Z_n$. Thus every ray $R_f(\alpha)$ with $\alpha\in A$ lands at some point of $Z_n$. As $Z_n$ is finite, only finitely many external rays can land at points of $Z_n$. This contradicts the fact that $A$ is infinite. Therefore $C\cap J(f)\ne\varnothing$, so $C\in\mathcal P_n$.

For $\theta\notin\Theta_\infty$, choose $\varepsilon_n\to 0$ so that $\Phi_f^{-1}(\Omega_{\varepsilon_n}(\theta))$ lies in the bounded component of $\C\setminus f^{-n}(\mathcal E)$ and is disjoint from $f^{-n}(\Gamma)$. Then $\Phi_f^{-1}(\Omega_{\varepsilon_n}(\theta))\subset P_n$ for some $P_n\in\mathcal P_n$. As $\Omega_{\varepsilon_{n+1}}(\theta)\subset\Omega_{\varepsilon_n}(\theta)$, the pieces $P_{n+1}$ and $P_n$ intersect. By \ref{P3}, $P_{n+1}\subset P_n$. By the definition of the impression, $I(\theta)\subset\bigcap_{n\ge 0}\cl{P_n}$. Hence $I(\theta)$ is a singleton by~\eqref{eq:3.3}.

Now let $\theta\in\Theta_\infty$, and let $v\in Z_\infty$ be the landing point of $R_f(\theta)$. Since $d\Theta\subset\Theta$, the ray $R_f(\theta)$ lies in $f^{-n}(\Gamma)$ for all sufficiently large $n$. For each such $n$, choose $\varepsilon_n>0$ small enough that $U_n=\Phi_f^{-1}(\Omega_{\varepsilon_n}(\theta))$ lies inside $f^{-n}(\mathcal E)$ and is disjoint from every other ray of $f^{-n}(\Gamma)$.

The two components of $U_n\setminus R_f(\theta)$ lie in components of $\C\setminus f^{-n}(\Gamma)$ that intersect $J(f)$. By definition, they are contained in puzzle pieces $P_n^+$ and $P_n^-$, respectively. As $R_f(\theta)$ lands at $v$, we have $v\in\cl{P_n^+}\cap\cl{P_n^-}$. It follows that $\cl{U_n}\subset\cl{P_n^+}\cup\cl{P_n^-}\subset Y_n(v)$. Thus $I(\theta)\subset Y_n(v)$ for all sufficiently large $n$. Taking the intersection over these $n$, we obtain $I(\theta)\subset e(v)=\{v\}$.

All prime-end impressions are singletons. Carath\'eodory's boundary extension criterion~\cite{b28} implies that $J(f)$ is locally connected.
\end{proof}

We now return to the original polynomial $f$ in Theorem~\ref{thm:1.1}. The following proposition allows us to choose a suitable iterate of $f$.

\begin{proposition}\label{prop:4.2}
Suppose that $f$ satisfies the hypotheses of Theorem~\ref{thm:1.1}. There is a finite set $\Sigma\subset J(f)$ with the following properties.
\begin{enumerate}
 \item $f(\Sigma)=\Sigma$, and every point of $\Sigma$ is biaccessible.
 \item If $G=f^q|_U$, $q\ge 1$, is polynomial-like with $K(G)$ connected, $K(G)\subset J(f)$ and $K(G)\subsetneq K(f)$, then $K(G)\cap\Sigma\ne\varnothing$.
\end{enumerate}
\end{proposition}

\begin{proof}
The set $\Crit(f)$ is finite, as is $\mathcal R(f,c)$ for each $c\in\Crit(f)$. Thus only finitely many pairs $(q,K(G))$ occur as $G$ ranges over all renormalizations of $f$ and $q$ denotes the period of $G$. For each such pair with $K(G)\subset J(f)$, choose one representative. Write
\[
 G_j=f^{q_j}|_{U_j}:U_j\longrightarrow V_j \quad\text{and}\quad
 K_j=K(G_j) \quad\text{for }1\le j\le\ell.
\]
Each $K_j$ is a non-singleton full continuum in $J(f^{q_j})=J(f)$ with $f^{q_j}(K_j)=K_j$. Every fixed point of $f^{q_j}$ in $K_j$ is repelling or parabolic. By Theorem~\ref{thm:3.1}, some fixed point $a_j\in K_j$ of $f^{q_j}$ has a landing external ray $R$ with $f^{q_j}(R)\ne R$. The distinct rays $R$ and $f^{q_j}(R)$ both land at $a_j$. Thus $a_j$ is biaccessible.

Set $\Sigma=\bigcup_{j=1}^{\ell}\orb_f(a_j)$, with $\Sigma=\varnothing$ if $\ell=0$. Then $\Sigma$ is finite and $f(\Sigma)=\Sigma$. Since $f$ is locally conformal along the orbit of each $a_j$, distinct rays landing at $a_j$ have distinct images under every iterate of $f$. As a result, every point of $\Sigma$ is biaccessible, which proves~(i).

To prove~(ii), let $G=f^q|_U$ be as in the statement and set $L=K(G)$. By Proposition~\ref{prop:4.1}, there is a renormalization $G_*$ with $K(G_*)\subset f^i(L)$ for some $0\le i<q$. Since $f^i(L)\subset J(f)$, we have $K(G_*)=K_j$ for some $j$. Thus $a_j\in f^i(L)$ and $f^{q-i}(a_j)\in f^q(L)\cap\Sigma=L\cap\Sigma$.
\end{proof}

\begin{proof}[Proof of Theorem~\ref{thm:1.1}]
Choose $\Sigma$ for $f$ as in Proposition~\ref{prop:4.2}. Every point of $\Sigma$ is periodic, and only finitely many external rays land at these points. All these rays are periodic~\cite[\S18]{b24}. Choose $m\ge 1$ so that $\ft=f^m$ satisfies \ref{A1} and \ref{A2} and fixes each point of $\Sigma$ and each external ray landing there. Construct the puzzle of Section~\ref{sec:2} for $\ft$. Since every point of $\Sigma$ is a biaccessible fixed point of $\ft$, we have $\Sigma\subset Z$.

Let $G=\ft^q|_U$, $q\ge 1$, be polynomial-like. Suppose that $K(G)$ is connected, $K(G)\subset J(\ft)$ and $K(G)\subsetneq K(\ft)$. Since $G=f^{mq}|_U$, $J(\ft)=J(f)$ and $K(\ft)=K(f)$, Proposition~\ref{prop:4.2}(ii) applied to $f$ implies that $K(G)\cap\Sigma\ne\varnothing$. At every point of this intersection, $\ft$ fixes all landing external rays. Proposition~\ref{prop:3.1} applied to $\ft$ now implies that every end is a singleton. By Lemma~\ref{lem:4.5}, $J(\ft)=J(f)$ is locally connected.
\end{proof}

\section{Topological conjugacy}\label{sec:5}
In Subsection~\ref{sub:5.1}, we prove that (i) implies (ii) in Theorem~\ref{thm:1.2}. In Subsection~\ref{sub:5.2}, we modify a topological conjugacy on the Fatou set in preparation for the proof that (ii) implies (iii).

\subsection{Uniform convergence of the lifts}\label{sub:5.1}

Throughout this subsection, $f$ and $g$ satisfy the hypotheses of Theorem~\ref{thm:1.2}. Set $d=\deg f=\deg g$. We use the spherical metric for diameters and Hausdorff distances.

We first show that $f$ admits a fundamental set. For each cycle of Fatou components, choose one component $U$ and denote its period by $p$. If $U$ is attracting or superattracting, take a sufficiently small disk $A$ centered at the periodic point in a linearizing or B\"ottcher coordinate for $f^p$, respectively. This includes the case of infinity.

If $U$ is parabolic, let $a\in\partial U$ be the parabolic fixed point of $f^p$ associated with $U$. Choose a sufficiently small attracting petal $A\subset U$ of $f^p$ at $a$ such that $\cl{A}\cap\partial U=\{a\}$ and a Fatou coordinate maps $A$ onto a right half-plane.

In all cases, $f^p(A)\subset A$ and every point of $U$ eventually enters $A$ under iteration of $f^p$. By Sullivan's no-wandering-domain theorem~\cite{b31}, every Fatou component is preperiodic. The union of the sets $f^i(A)$, $0\le i<p$, over all cycles therefore satisfies~\eqref{eq:1.1}. Its intersection with each attracting or superattracting periodic Fatou component $B$ is relatively compact in $B$. Thus this union is a fundamental set of $f$.

\begin{proposition}\label{prop:5.1}
Suppose that $h_0$ and $h_1$ realize a combinatorial equivalence from $f$ to $g$. Successive lifts of the isotopy in Definition~\ref{def:1.2} define a sequence of homeomorphisms $\{h_n\}_{n\ge 0}$ of $\Chat$ such that $h_n\circ f=g\circ h_{n+1}$. Then $h_n$ converges uniformly on $\Chat$ to an orientation-preserving homeomorphism $h$ satisfying
\[
 h\circ f=g\circ h\quad\text{on }\Chat \qquad\text{and}\qquad
 h=h_0\quad\text{on }P_f\cup\mathcal D_f.
\]
\end{proposition}

Let $\mathcal D_f$, $\mathcal D_g$ and the isotopy $\{h_t\}_{0\le t\le 1}$ be as in Definition~\ref{def:1.2}. Then $h_t=h_0$ on $P_f\cup\mathcal D_f$ for every $t\in[0,1]$. For a holomorphic map $F$, let $\mathrm{CV}_F$ denote its set of critical values. In particular, $\mathrm{CV}_f=f(\Crit(f))\cup\{\infty\}$ on $\Chat$, and similarly for $g$. Note that $\mathrm{CV}_f\subset P_f$ and $\mathrm{CV}_g\subset P_g$. Since $h_0\circ f=g\circ h_1$, we have $h_0(\mathrm{CV}_f)=\mathrm{CV}_g$ and $h_0\circ f=g\circ h_0$ on $P_f$. By iteration and continuity, $h_0(P_f)=P_g$.

Since the isotopy is relative to $P_f$, we have $h_t(\mathrm{CV}_f)=h_0(\mathrm{CV}_f)=\mathrm{CV}_g$ for all $t\in[0,1]$. We can therefore lift $h_t\circ f$ on $\Chat\setminus f^{-1}(\mathrm{CV}_f)$ through the covering
\[
 g:\Chat\setminus g^{-1}(\mathrm{CV}_g)\longrightarrow
 \Chat\setminus\mathrm{CV}_g
\]
starting at $h_1$. Denote the lift by $\{h_{1+t}\}_{0\le t\le 1}$. Similarly, lift $h_t^{-1}\circ g$ through $f$ starting at $h_1^{-1}$. By the uniqueness of lifts, the two lifts are inverse to each other.

For $z\in f^{-1}(\mathrm{CV}_f)$, set $h_{1+t}(z)=h_1(z)$. Let $W$ be a sufficiently small disk about $h_1(z)$. Then $h_0(f(z))\notin g(\partial W)$. For $w$ sufficiently close to $z$, we have $h_1(w)\in W$ and $h_t(f(w))\notin g(\partial W)$ for all $t\in[0,1]$. It follows that $h_{1+t}(w)\in W$ for all $t\in[0,1]$. This proves the continuity of the extension.

For every $z\in f^{-1}(P_f\cup\mathcal D_f)$, the path $t\mapsto h_{1+t}(z)$ lies in the finite set $g^{-1}(h_0(f(z)))$ and hence is constant. Since $P_f\cup\mathcal D_f$ is forward invariant, we can repeat this argument. Inductively, for every $n\ge 0$, we obtain
\[
 h_n\circ f=g\circ h_{n+1},\qquad
 h_n\simeq h_{n+1}\quad\text{rel }f^{-n}(P_f\cup\mathcal D_f).
\]
Since $g^n\circ h_n=h_0\circ f^n$ and $h_0(\mathcal D_f)=\mathcal D_g$, we have
\[
 h_n(f^{-n}(\mathcal D_f))=g^{-n}(\mathcal D_g),\qquad
 h_m=h_n\quad\text{on }f^{-n}(\mathcal D_f)\quad\text{for }m\ge n.
\]

By~\eqref{eq:1.1}, the open sets $f^{-n}(\mathcal D_f)$ increase to $ F(f)$. The same holds for $g$. Thus we can define an orientation-preserving homeomorphism $h_F: F(f)\to F(g)$ by setting $h_F=h_n$ on $f^{-n}(\mathcal D_f)$ for each $n\ge 0$. Then $h_F\circ f=g\circ h_F$ by the lifting relation. Moreover, $h_n=h_F$ on each compact subset of $ F(f)$ for all sufficiently large $n$. The same holds for $h_n^{-1}$ and $h_F^{-1}$ on $ F(g)$.

Furthermore, if $z_j\to x\in J(f)$ and $n_j\to\infty$, then
\begin{equation}\label{eq:5.1}
 \dist(h_{n_j}(z_j),J(g))\longrightarrow 0,
\end{equation}
where $\dist$ denotes the Euclidean distance in $\C$. Otherwise, passing to a subsequence, we may assume that $y_j=h_{n_j}(z_j)\to y\in F(g)$. Since $y_j$ eventually lies in a compact subset of $ F(g)$, we have $z_j=h_{n_j}^{-1}(y_j)=h_F^{-1}(y_j)$ for all sufficiently large $j$. Thus $x=h_F^{-1}(y)\in F(f)$, a contradiction.

We now study the behavior of the lifts near preperiodic points of $J(f)$. Let $\Phi_f$ and $\Phi_g$ be B\"ottcher coordinates at infinity. By Theorem~\ref{thm:1.1}, both $J(f)$ and $J(g)$ are locally connected, so $\Phi_f^{-1}$ and $\Phi_g^{-1}$ extend continuously to $\Sone$. For $t\in\T$, set $\gamma_f(t)=\Phi_f^{-1}(e^{2\pi it})$ and $\gamma_g(t)=\Phi_g^{-1}(e^{2\pi it})$.

\begin{lemma}\label{lem:5.1}
The map $\Phi_g\circ h_F\circ\Phi_f^{-1}$ extends continuously to $\Sone$. Its restriction to $\Sone$ is a rotation $e^{2\pi it}\mapsto e^{2\pi i(t+\theta)}$ for some $\theta\in\T$ satisfying $(d-1)\theta=0$.
\end{lemma}

\begin{proof}
Since $h_F$ fixes infinity, it maps the basin of infinity of $f$ onto that of $g$. Then $\Phi_g\circ h_F\circ\Phi_f^{-1}$ is an orientation-preserving homeomorphism of $\{|z|>1\}$ that commutes with $z\mapsto z^d$.

Let $\widetilde h_F:(0,\infty)\times\mathbb R\to(0,\infty)\times\mathbb R$ be a lift of $\Phi_g\circ h_F\circ\Phi_f^{-1}$ under the covering $(s,t)\mapsto e^{s+2\pi it}$. Since $h_F$ preserves orientation and fixes infinity, we have $\widetilde h_F(s,t+1)=\widetilde h_F(s,t)+(0,1)$. The equality $h_F\circ f=g\circ h_F$ implies that $\widetilde h_F(ds,dt)=d\widetilde h_F(s,t)+(0,k)$ for some $k\in\mathbb Z$.

Set $\theta=-k/(d-1)$ and $\Delta(s,t)=\widetilde h_F(s,t)-(s,t+\theta)$. Then $\Delta(s,t+1)=\Delta(s,t)$ and $\Delta(ds,dt)=d\Delta(s,t)$. By periodicity, $|\Delta|\le M$ on $[1,d]\times\mathbb R$ for some $M>0$. For $0<s<1$, choose $j\ge 1$ such that $1\le d^js<d$. Then $|\Delta(s,t)|=d^{-j}|\Delta(d^js,d^jt)|\le d^{-j}M\le Ms$. Hence $\Delta(s,t)\to 0$ uniformly in $t$ as $s\to 0$. This proves the lemma.
\end{proof}

Replacing $\Phi_g$ by $e^{-2\pi i\theta}\Phi_g$, we may assume that $\theta=0$. We use this new coordinate to define $R_g(t)$ and $\gamma_g(t)$ for the rest of this subsection. Then $h_F(z)\to\gamma_g(t)$ as $z\to\gamma_f(t)$ along the external ray $R_f(t)$.

\begin{lemma}\label{lem:5.2}
Let $\alpha:[0,1]\to\C\setminus P_g$ be a path and let $\alpha_j$ be a lift of $\alpha$ by $g^{m_j}$, where $m_j\to\infty$. If $\dist(\alpha_j(0),J(g))\to 0$, then $\diam\alpha_j([0,1])\to 0$.
\end{lemma}

\begin{proof}
Suppose first that $\alpha([0,1])$ is contained in a bounded open disk $D$ disjoint from $P_g$. Since $\mathrm{CV}_{g^{m_j}}\subset P_g$, there exists an inverse branch $\phi_j$ of $g^{m_j}$ on $D$ such that $\alpha_j=\phi_j\circ\alpha$.

Choose $R>0$ such that $D\subset B(0,R)$ and $|g(z)|>|z|$ for $|z|\ge R$. Then $\phi_j(D)\subset B(0,R)$ for every $j$. By Montel's theorem, $\{\phi_j\}$ is a normal family. Passing to a subsequence, suppose that $\phi_j\to\phi$ locally uniformly on $D$. By assumption, $\phi(\alpha(0))\in J(g)$. If $\phi$ is nonconstant, then $\phi(D)$ is open and intersects the basin of infinity since $J(g)$ is its boundary. Choose $w\in D$ such that $\phi(w)$ belongs to this basin. Since $g^n\to\infty$ locally uniformly there, we have $g^{m_j}(\phi_j(w))\to\infty$, contradicting $g^{m_j}(\phi_j(w))=w$. Every subsequential limit is therefore constant. Since $\alpha([0,1])$ is compact in $D$, we obtain $\diam\alpha_j([0,1])\to 0$.

In general, subdivide $\alpha$ into finitely many subpaths, each contained in a bounded open disk disjoint from $P_g$. By the first case, the lifts of the first subpath have diameters tending to zero. Hence their endpoints approach $J(g)$. Applying the same argument successively to the remaining subpaths, we obtain the conclusion.
\end{proof}

\begin{lemma}\label{lem:5.3}
Let $a\in J(g)$ be a fixed point of $G=g^q$ such that $|G'(a)|>1$ or $G'(a)=1$. Let $\eta$ be the local inverse of $G$ fixing $a$. For every neighborhood $W$ of $a$, there exists a neighborhood $N\subset W$ of $a$ such that $\eta^n(N\setminus\mathcal D_g)\subset W$ for all $n\ge 0$ and $\eta^n\to a$ uniformly on $N\setminus\mathcal D_g$.
\end{lemma}

\begin{proof}
Choose a sufficiently small closed disk $B\subset W$ centered at $a$ such that $G$ is univalent on $B$ and $\eta$ is defined on $B$. We claim that
\[
 J(g)\cap\bigcap_{n\ge 0}G^{-n}(B)=\{a\}.
\]
If $a$ is repelling, this follows from $|\eta'(a)|<1$. Suppose that $G'(a)=1$. Write $G(a+u)=a+u+cu^{\nu+1}+O(u^{\nu+2})$, where $c\ne 0$ and $\nu\ge 1$. For $w(u)=-1/(\nu cu^\nu)$, we have $w(G(a+u)-a)=w(u)+1+O(u)$. If $B$ is sufficiently small, the real part of $w$ increases by at least $1/2$ at each iterate in $B\setminus\{a\}$. Hence every orbit in $B\setminus\{a\}$ that remains there converges to $a$. Such an orbit eventually enters an attracting petal of $G$ by the Leau--Fatou flower theorem. It therefore lies in $ F(g)$. This proves the claim.

For $n\ge 0$, set $K_n=\bigcap_{j=0}^n G^{-j}(B\setminus\mathcal D_g)$. By~\eqref{eq:1.1} and the forward invariance of $\mathcal D_g$, every point in $ F(g)$ eventually enters $\mathcal D_g$ under iteration of $G$. It follows that the compact sets $K_n$ decrease to $\{a\}$.

Choose $m\ge 0$ such that $\eta(K_m)\subset B$. Since $G(\mathcal D_g)\subset\mathcal D_g$, we have $\eta(K_n)\subset K_{n+1}$ for every $n\ge m$. Choose a neighborhood $N$ of $a$ such that $\eta^j(N)\subset B$ for $0\le j\le m$. If $z\in N\setminus\mathcal D_g$, then $\eta^j(z)\notin\mathcal D_g$ for $0\le j\le m$. Thus $\eta^m(z)\in K_m$. By induction, $\eta^n(z)\in K_n$ for every $n\ge m$. The assertion follows since $\diam K_n\to 0$.
\end{proof}

\begin{lemma}\label{lem:5.4}
	Let $x\in J(f)$ be preperiodic and let $z_j\to x$ and $n_j\to\infty$. Suppose that all $z_j$ lie on the same rational external ray landing at $x$ or that all $z_j$ lie on the boundary of a single puzzle piece constructed as in Section~\ref{sec:2} for an iterate of $f$. Then
\[
 d_{\Chat}(h_{n_j}(z_j),h_{n_j}(x))\longrightarrow 0,
\]
where $d_{\Chat}$ denotes the spherical distance on $\Chat$. The same conclusion holds for $\{h_n^{-1}\}$ after interchanging $f$ and $g$.
\end{lemma}

\newcounter{partfive}
\begin{proof}
	\refstepcounter{partfive}\label{part:5.4.1}%
	\emph{\thepartfive. Periodic external rays and the arc $\gamma$.} Let $\ft=f^m$ be the iterate used to construct the puzzle. Suppose that $x$ is the landing point of a periodic external ray or the endpoint of $\gamma$ on $\partial B$, where $B$ is an attracting or superattracting fixed Fatou component of $\ft$. Choose a multiple $q$ of $m$ such that $f^q$ fixes $x$ and, in the first case, the ray. If $x\in P_f$, then $h_n(x)=h_0(x)$ for all $n$, so $h_0(x)\in J(g)$ by~\eqref{eq:5.1} and $g^q(h_0(x))=h_0(x)$. Replacing $q$ by a multiple, we may assume that each of these fixed points is repelling or has multiplier one.
	
	Let $\xi$ be the local inverse of $f^q$ fixing $x$. In B\"ottcher coordinates, $\xi$ maps a terminal segment of the periodic ray into itself. Near $x$, $\xi$ also maps $\gamma$ into itself. In fact, $\gamma\subset\ft(\gamma)\subset f^q(\gamma)$, and $x$ is its only point mapped to $x$ by $f^q$, since $\gamma\setminus\{x\}\subset B$. The assertion follows by compactness of $\gamma$ and local univalence at $x$.
	
	In the external ray case, set $B=B_\infty\cup\{\infty\}$. The basin of infinity contains no finite postcritical point. If $B$ is bounded, the successive returns of each critical orbit entering $B$ converge to the attracting or superattracting point. Since $\mathcal D_f\cap B\Subset B$ and $f$ has only finitely many critical points, $x\notin\cl{B\cap(P_f\cup\mathcal D_f)}$. Thus a sufficiently short terminal segment $I$ of the ray or $\gamma$, including $x$, satisfies $(I\setminus\{x\})\cap(P_f\cup\mathcal D_f)=\varnothing$.
	
	By Lemma~\ref{lem:5.3} applied to $f$, we can take $I$ so short that all $I_j=\xi^j(I)$ lie on the same arc and $\diam I_j\to0$. Since $I$ and $\xi(I)$ are terminal segments of the same arc, we have $\xi(I)\subset I$. Otherwise $I\subset I_j$ for all $j$, a contradiction. Let $z_0$ be the other endpoint of $I$ and let $C$ be the subarc joining $z_0$ to $\xi(z_0)$. Then $I_j=\{x\}\cup\bigcup_{k\ge j}\xi^k(C)$.
	
	\smallskip\noindent
	\refstepcounter{partfive}\label{part:5.4.2}%
	\emph{\thepartfive. Images of $I_j$.} For each fixed integer $r\ge0$, we claim that
	\[
	\diam h_{qj+r}(I_j)\longrightarrow0
	\quad\text{as }j\to\infty.
	\]
	Since $g^{qj}\circ h_{qj+r}=h_r\circ f^{qj}$, $h_{qj+r}(I_j)$ is a lift of $h_r(I)$ by $g^{qj}$ starting at $h_{qj+r}(x)$. By~\eqref{eq:5.1}, $\dist(h_{qj+r}(x),J(g))\to0$. If $x\notin P_f$, then $h_r(I)$ is disjoint from $P_g$ since $h_r(P_f)=P_g$. Thus the claim follows from Lemma~\ref{lem:5.2}.
	
	Suppose that $x\in P_f$ and set $a=h_0(x)$. Then $h_n(x)=a$ for all $n$. Let $\eta$ be the local inverse of $g^q$ fixing $a$ and let $N$ be as in Lemma~\ref{lem:5.3}. Since $h_r(\mathcal D_f)=\mathcal D_g$, the arc $h_r(I)$ is disjoint from $\mathcal D_g$. Choose an initial subarc of $h_r(I)$ contained in $N$. Its lift starting at $a$ coincides with its image under $\eta^j$ by local univalence and hence converges uniformly to $a$. The remaining subarc is disjoint from $P_g$, and the initial point of its lift tends to $a$. Applying Lemma~\ref{lem:5.2} to this subarc completes the proof of the claim.
	
	Since $C$ is a compact subset of $F(f)$, choose $m_0\ge0$ such that $C\subset f^{-m_0}(\mathcal D_f)$. For $n\ge m_0$, write $n=qj+r$, where $m_0\le r<m_0+q$. Suppose first that $I$ lies on the external ray $R_f(t)$ apart from $x$. Since $\xi^j(z_0)\in f^{-(qj+m_0)}(\mathcal D_f)$, we have $h_n(\xi^j(z_0))=h_F(\xi^j(z_0))\to\gamma_g(t)$. As $x,\xi^j(z_0)\in I_j$ and $r$ takes only finitely many values, the claim implies that $h_n(x)\to\gamma_g(t)$. Every periodic point in $J(f)$ is repelling or parabolic and hence is the landing point of a periodic external ray~\cite[\S18]{b24}. Thus $\{h_n(x)\}$ converges for every periodic point $x\in J(f)$.
	
	For either choice of $I$, let $z\in\xi^k(C)$ and set $s=\min\{j,k\}$. Then $z,x\in I_s$ and $h_n(z)=h_{qs+r}(z)$. Indeed, if $k<j$, then $z\in f^{-(qk+m_0)}(\mathcal D_f) \subset f^{-(qk+r)}(\mathcal D_f)$, so both maps agree with $h_F$ at $z$. Consequently,
	\[
	d_{\Chat}(h_n(z),h_n(x))
	\le\diam h_{qs+r}(I_s)
	+d_{\Chat}(h_{qs+r}(x),h_n(x)).
	\]
	As $z\to x$ along $I$, we have $k\to\infty$ since each $\xi^k(C)$ is compact and disjoint from $x$. Thus $s\to\infty$ as $n\to\infty$ and $z\to x$. Both terms tend to zero by the claim and the convergence of $\{h_n(x)\}$. This proves the assertion in these two cases.
	
	\smallskip\noindent
	\refstepcounter{partfive}\label{part:5.4.3}%
	\emph{\thepartfive. Parabolic Fatou components.} Let $D$ be the attracting petal at $x\in\partial B$ used to construct $\Gamma_B$ in Section~\ref{sec:2}. For connected sets $A_j\subset\cl{D}$ containing $x$ such that $\diam A_j\to0$, we claim that $\diam h_{n_j}(A_j)\to0$.
	
	For $w\in B$, we have $\ft^k(w)\to x$ and $\ft^k(w)\in\mathcal D_f$ for all sufficiently large $k$ by~\eqref{eq:1.1}. Thus $x\in\cl{\mathcal D_f}$ and $h_n(x)=h_0(x)=a$ for all $n$. By~\eqref{eq:5.1}, $a\in J(g)$, and the lifting relation implies that $g^m(a)=a$. Choose a multiple $q$ of $m$ such that $G=g^q$ satisfies $|G'(a)|>1$ or $G'(a)=1$. By the proof of Lemma~\ref{lem:5.3}, $J(g)\cap\bigcap_{k\ge0}G^{-k}(\cl{W})=\{a\}$ for every sufficiently small disk $W$ centered at $a$.
	
	Set $T_j=\bigcup_{k\ge0}f^{qk}(A_j)$. Each $T_j$ is connected, contains $x$ and satisfies $f^q(T_j)\subset T_j$. Since $\ft^k\to x$ uniformly on $\cl{D}$~\cite[\S7]{b24} and each $\ft^k$ is continuous at $x$, we have $\diam T_j\to0$.
	
	Suppose the claim fails. Taking $W$ sufficiently small and passing to a subsequence, we may assume that $h_{n_j}(A_j)\not\subset W$ for every $j$. Let $r_j$ be the least nonnegative integer such that $h_{r_j}(T_j)\not\subset W$. Then $r_j\to\infty$ by continuity of each $h_n$ at $x$. By connectedness, there exists $u_j\in T_j$ such that $h_{r_j}(u_j)\in\partial W$. Passing to a subsequence, we may assume that $h_{r_j}(u_j)\to y\in\partial W$. Since $u_j\to x$, we have $y\in J(g)$ by~\eqref{eq:5.1}.
	
	For each fixed $k\ge1$ and all sufficiently large $j$, the choice of $r_j$ implies that
	\[
	G^k(h_{r_j}(u_j))
	=h_{r_j-qk}(f^{qk}(u_j))\in W.
	\]
	Thus $y\in J(g)\cap\bigcap_{k\ge0}G^{-k}(\cl{W})=\{a\}$, contrary to $y\in\partial W$.
	
	\smallskip\noindent
	\refstepcounter{partfive}\label{part:5.4.4}%
	\emph{\thepartfive. Pullbacks.} Suppose that $z_j\to x$ along an arc $A$ ending at $x$ and let $A_j$ be the subarc joining $z_j$ to $x$. It suffices to find a fixed $\ell\ge0$ such that
	\[
	\diam g^\ell(h_{n_j}(A_j))
	=\diam h_{n_j-\ell}(f^\ell(A_j))\longrightarrow0.
	\]
	Indeed, every Hausdorff limit of $h_{n_j}(A_j)$ is a continuum on which $g^\ell$ is constant and hence is a singleton.
	
	For a rational external ray, take $\ell$ such that $f^\ell$ maps the ray onto a periodic ray. The required estimate follows from part~\ref{part:5.4.2} applied to any sequence of points in $f^\ell(A_j)$.
	
	Let $Q$ be a puzzle piece of depth $N$ for $\ft$ and $x\in\partial Q\cap J(f)$. By \ref{P1} and \ref{P6}, each sufficiently short subarc $A$ of $\partial Q$ ending at $x$ is disjoint from $J(f)$ except at $x$. Since $\ft^N(A)\subset\Gamma$, after shortening $A$, its image lies on a rational external ray and its landing point or in an internal graph $\Gamma_B$. The ray case follows as above.
	
	If $B$ is attracting or superattracting, we can take $\ft^N(A)$ disjoint from $\partial D_s$ since $\cl{D_s}\subset B$. Then $\ft^{N+1}(A)\subset\gamma$, so part~\ref{part:5.4.2} applies for $\ell=m(N+1)$. If $B$ is parabolic, then $\ft^N(A)\subset\partial D_s$ and $\ft^{N+s}(A)\subset\partial D$. The sets $\ft^{N+s}(A_j)$ are connected, contain the parabolic point and have diameters tending to zero. Part~\ref{part:5.4.3} applies for $\ell=m(N+s)$. This proves the assertion for $\{h_n\}$.
	
	The same argument applies to $\{h_n^{-1}\}$ after interchanging $f$ and $g$.
\end{proof}

Since $\infty$ is fixed, \eqref{eq:1.1} implies that $\infty\in\mathcal D_f$. For $t\in\mathbb Q/\mathbb Z$, choose $R>1$ so large that the equipotential of radius $R$ is contained in $\mathcal D_f$. Then $z_n=\Phi_f^{-1}(R^{1/d^n}e^{2\pi it})$ belongs to $f^{-n}(\mathcal D_f)$ and tends to $\gamma_f(t)$ along $R_f(t)$. It follows that $h_n(z_n)=h_F(z_n)\to\gamma_g(t)$. By Lemma~\ref{lem:5.4}, $h_n(\gamma_f(t))\to\gamma_g(t)$. Similarly, $h_n^{-1}(\gamma_g(t))\to\gamma_f(t)$.

Consequently, two rational external rays of $f$ land at the same point if and only if the two rays of $g$ of the same angles land at the same point. Since every preperiodic point in the Julia set is the landing point of a rational external ray~\cite{b20}, the map $\gamma_f(t)\mapsto\gamma_g(t)$, $t\in\mathbb Q/\mathbb Z$, is a bijection between the preperiodic points in $J(f)$ and those in $J(g)$.

\begin{proof}[Proof of Proposition~\ref{prop:5.1}]
	Suppose that $\{h_n\}$ is not equicontinuous at a point $x\in\Chat$. Then there exist $\varepsilon>0$, a sequence $n_j\to\infty$ and points $x_j\to x$ such that $d_{\Chat}(h_{n_j}(x_j),h_{n_j}(x))\ge\varepsilon$. Since $h_n=h_F$ on each compact subset of $ F(f)$ for all sufficiently large $n$, we have $x\in J(f)$.
	
	Let $E_j$ be a shortest spherical arc joining $x$ to $x_j$. Passing to a subsequence, we may assume that $h_{n_j}(E_j)$ converges in the Hausdorff metric to a continuum $L$ of diameter at least $\varepsilon$. For each $y\in L$, there exist $z_j\in E_j$ such that $h_{n_j}(z_j)\to y$. Since $z_j\to x$, it follows from~\eqref{eq:5.1} that $L\subset J(g)$.
	
	Choose two distinct points $y_1,y_2\in L$ that are not preperiodic. Construct the puzzle for an iterate of $g$ as in the proof of Theorem~\ref{thm:1.1}. Since every end is a singleton and every satellite end consists of a preperiodic point, $e(y_1)$ and $e(y_2)$ are primitive ends. By $\bigcap_{n\ge 0}\cl{P_n(y_i)}=\{y_i\}$ for $i=1,2$, we can choose $n$ so large that the pieces $Q_i=P_n(y_i)$ have disjoint closures.
	
	For all sufficiently large $j$, the continuum $h_{n_j}(E_j)$ intersects both $Q_1$ and $Q_2$ and hence both boundaries. Choose $w_{i,j}\in h_{n_j}(E_j)\cap\partial Q_i$. Passing to a subsequence, we may assume that $w_{i,j}\to v_i$ for $i=1,2$. Since $v_i\in L\cap\partial Q_i\subset J(g)\cap\partial Q_i$, the points $v_1,v_2$ are distinct and preperiodic by \ref{P6}. By Lemma~\ref{lem:5.4} applied to $\{h_n^{-1}\}$ on $\partial Q_i$, we have
	\[
	d_{\Chat}(h_{n_j}^{-1}(w_{i,j}),h_{n_j}^{-1}(v_i))
	\longrightarrow 0\quad\text{for }i=1,2.
	\]
	Since $h_{n_j}^{-1}(w_{i,j})\in E_j$, we obtain $h_{n_j}^{-1}(v_i)\to x$ for $i=1,2$. This contradicts the injectivity of the correspondence between preperiodic points proved above. Therefore, $\{h_n\}$ is equicontinuous on $\Chat$. By symmetry, the family $\{h_n^{-1}\}$ is also equicontinuous on $\Chat$.
	
	By the Arzel\`a--Ascoli theorem and the density of $ F(f)$ and $ F(g)$ in $\Chat$, the sequences $\{h_n\}$ and $\{h_n^{-1}\}$ converge uniformly to continuous extensions of $h_F$ and $h_F^{-1}$, respectively. These extensions are inverse to each other. Therefore the extension $h$ of $h_F$ is an orientation-preserving homeomorphism of $\Chat$. Passing to the limit in $h_n\circ f=g\circ h_{n+1}$, we obtain $h\circ f=g\circ h$. Moreover, $h=h_0$ on $P_f\cup\mathcal D_f$.
\end{proof}

\subsection{Quasiconformality on the Fatou set}\label{sub:5.2}

We now modify a given topological conjugacy on the Fatou set while preserving its values on the Julia set.

Let $f$ and $g$ be polynomials of degree at least two. Suppose that $J(f)$ and $J(g)$ are connected and locally connected and that neither polynomial has an irrationally indifferent cycle.

\begin{proposition}\label{prop:5.2}
Let $h$ be a topological conjugacy from $f$ to $g$. Then there exist a topological conjugacy $H$ from $f$ to $g$ and a constant $K\ge 1$ such that
\begin{enumerate}
 \item $H=h$ on $J(f)$.
 \item $H|_U$ is $K$-quasiconformal for every Fatou component $U$ of $f$.
\end{enumerate}
\end{proposition}

\newcounter{stepfive}
\begin{proof}
We have $h( F(f))= F(g)$ and $h(J(f))=J(g)$. The correspondence $U\mapsto h(U)$ preserves the period and type of each periodic Fatou component. Every bounded Fatou component of $f$ or $g$ is preperiodic and is a Jordan disk~\cite{b29,b31}.

Let $U$ be a bounded Fatou component of $f$ of period $p$. Set $\Omega_f=\bigcup_{n\ge 0}f^{-n}(U)$ and $\Omega_g=h(\Omega_f)$. Write $\mathrm{GO}(z)=\bigcup_{m,n\ge 0}f^{-m}(f^n(z))$ for the grand orbit of $z$ under $f$. Choose $b\in U$ so that $\mathrm{GO}(b)$ contains no critical or periodic point.

In Steps~\ref{step:5.2.1} and~\ref{step:5.2.2}, we construct a quasiconformal conjugacy $H:\Omega_f\to\Omega_g$ such that $H=h$ on $\mathrm{GO}(b)$ and $H(V)=h(V)$ for every component $V$ of $\Omega_f$. In Step~\ref{step:5.2.3}, we use $\mathrm{GO}(b)$ to determine the boundary values of $H$.

\smallskip\noindent
\refstepcounter{stepfive}\label{step:5.2.1}%
\textbf{Step \thestepfive. Attracting and parabolic Fatou components.} Choose $A\subset U$ as in the construction of a fundamental set in Subsection~\ref{sub:5.1}. Then $f^p(A)\subset A$ and $\Omega_f=\bigcup_{n\ge 0}f^{-n}(A)$. In the attracting case, let $z_0\in U$ be the fixed point of $f^p$ and set $\lambda=(f^p)'(z_0)$, $0<|\lambda|<1$. Following~\cite[proof of Theorem~6.5]{b23}, we use the linearizing or Fatou coordinate $\psi$ on $A$ and write $\psi\circ f^p=T\circ\psi$. Set
\[
 (T(w),S_f,Z_f)=
 \begin{cases}
  (\lambda w,\C^*/\lambda^{\mathbb Z},\mathrm{GO}(z_0))
      &\text{if }U\text{ is attracting},\\
  (w+1,\C/\mathbb Z,\varnothing)
      &\text{if }U\text{ is parabolic}.
 \end{cases}
\]
Since $Z_f\cap f^{-n}(A)=f^{-n}(Z_f\cap A)$ is finite for each $n$, $Z_f$ is relatively closed and discrete in $\Omega_f$.

For $z\in\Omega_f\setminus Z_f$, set $q_f(z)=[\psi(f^n(z))]\in S_f$ whenever $f^n(z)\in A$. Note that all such $n$ are congruent modulo $p$, so $q_f$ is well-defined and $q_f\circ f=q_f$. The map $q_f$ is holomorphic. Every $T$-orbit intersects $\psi(A)$, so $q_f$ is onto. By univalence of $\psi$, $q_f^{-1}(q_f(z))=\mathrm{GO}(z)$.

Set
\[
 S_f^{\mathrm{crit}}=q_f\bigl(\Crit(f)\cap(\Omega_f\setminus Z_f)\bigr),
 \qquad Y_f=S_f\setminus S_f^{\mathrm{crit}},\qquad X_f=q_f^{-1}(Y_f).
\]
The set $X_f$ is completely invariant and contains no critical point of $f$. Hence $f:X_f\to X_f$ is a covering. The coordinate on $A$ and forward iteration show that $\pi_f=q_f|_{X_f}$ is locally biholomorphic.
Let $\sigma$ be a local section of $\pi_f$ over a small disk $W\subset Y_f$. Since the fibers of $\pi_f$ are grand orbits, the lifts of $f^n\circ\sigma$ through $f^m:X_f\to X_f$, $m,n\ge0$, are sections whose images cover $\pi_f^{-1}(W)$. By local injectivity, any two such images are disjoint or identical. Thus $\pi_f:X_f\to Y_f$ is a covering.

Use the analogous notation for $g$ and $h(U)$. Since $h$ preserves grand orbits and $q_f,q_g$ are open, $h$ induces an orientation-preserving homeomorphism $\bar h_0:S_f\to S_g$ satisfying $\bar h_0\circ q_f=q_g\circ h$. As $h$ maps critical points to critical points, $\bar h_0(S_f^{\mathrm{crit}})=S_g^{\mathrm{crit}}$ and $h(X_f)=X_g$.

We now deform $\bar h_0$ to a quasiconformal homeomorphism. We mark the points of $S_f^{\mathrm{crit}}\cup\{\pi_f(b)\}$ so that the deformation preserves the values of $\bar h_0$ at these points. In the attracting case, $S_f$ and $S_g$ are compact tori. In the parabolic case, we identify both cylinders with $\C^*$. The homeomorphism $\bar h_0$ induces a bijection between their ends and thus extends to a homeomorphism of $\Chat$. We also mark the two ends in this case.

On these compact surfaces, choose an isotopy $\{\bar h_t\}_{0\le t\le 1}$ from $\bar h_0$ to a diffeomorphism $\bar h_1$ relative to the marked points~\cite[\S\S1.4 and~2.1]{b13}. By compactness, $\bar h_1$ is quasiconformal.

Since $\bar h_t$ agrees with $\bar h_0$ on $S_f^{\mathrm{crit}}$, we have $\bar h_t(Y_f)=Y_g$ for every $t\in[0,1]$. By the homotopy lifting theorem, we can lift $\bar h_t\circ\pi_f$ through $\pi_g$ starting at $h|_{X_f}$. Denote the lift by $H_t:X_f\to X_g$. Then $H_0=h|_{X_f}$ and $\pi_g\circ H_t=\bar h_t\circ\pi_f$. Similarly, we lift $\bar h_t^{-1}\circ\pi_g$ through $\pi_f$ starting at $h^{-1}|_{X_g}$. By uniqueness of lifts, the two lifts are inverse to each other for every $t$. Thus $\{H_t\}_{0\le t\le 1}$ is an isotopy. As $\pi_f$ and $\pi_g$ are holomorphic coverings, $H_1$ has the same quasiconformal bound as $\bar h_1$.

For $z\in X_f$, the paths $H_t(f(z))$ and $g(H_t(z))$ lift $\bar h_t(\pi_f(z))$ from $h(f(z))$. By uniqueness of path lifting, $H_t\circ f=g\circ H_t$. For $z\in\mathrm{GO}(b)$, the path $\bar h_t(\pi_f(z))$ is constant, so $H_t(z)=h(z)$. Since the isotopy starts at $h|_{X_f}$, $H_t(V\cap X_f)=h(V)\cap X_g$ for each component $V$ of $\Omega_f$.

The set $q_f^{-1}(S_f^{\mathrm{crit}})\cap V$ is relatively closed and discrete in $V\setminus Z_f$. Since $h(V)$ is bounded, $H_1$ extends quasiconformally across these isolated points and then across $Z_f\cap V$. The same argument applies to $H_1^{-1}$. By openness, the extensions take values in the Jordan disks $h(V)$ and $V$, respectively. They are inverse by continuity. Thus $H_1$ extends to a quasiconformal conjugacy $H:\Omega_f\to\Omega_g$.

\smallskip\noindent
\refstepcounter{stepfive}\label{step:5.2.2}%
\textbf{Step \thestepfive. Superattracting Fatou components.} We adapt the interpolation in~\cite[proof of Lemma~3.1]{b21}. Since $h$ preserves local degrees, $f^p$ and $g^p$ have the same local degree $k\ge2$ at their superattracting fixed points. In B\"ottcher coordinates, both maps take the form $w\mapsto w^k$. Choose a disk $D=\{|w|<r_0\}\Subset U$, $0<r_0<1$, so small that $h(\cl{D})$ lies in the B\"ottcher coordinate neighborhood of $g^p$. In these coordinates, $h(0)=0$ and $h(w^k)=h(w)^k$ on $\cl{D}$.

For $w\in\cl{D}\setminus\{0\}$ and $n\ge1$, the relation $h(w^{k^n})=h(w)^{k^n}$ implies that $h$ maps the $k^n$-th roots of $w^{k^n}$ bijectively onto those of $h(w)^{k^n}$. By density and continuity, $h(w\Sone)=h(w)\Sone$. Since $h$ preserves orientation and fixes $0$, it preserves the cyclic order of these roots. Thus $h(e^{2\pi ij/k^n}w)=e^{2\pi ij/k^n}h(w)$ for every $j\in\mathbb Z$. By continuity, $h(e^{2\pi i\theta}w)=e^{2\pi i\theta}h(w)$ for all $w\in\cl{D}$ and $\theta\in\T$.

Set $\xi_0=-\log r_0$. In logarithmic coordinates $w=e^{-\xi+2\pi i\theta}$, we can write 
\[h(\xi,\theta)=(a(\xi),\theta+v(\xi))\quad 
\text{for } \xi\ge\xi_0,\] where $a$ and $v$ are continuous
real-valued functions. Since $h$ fixes $0$ and preserves the nesting of concentric circles, $a$ is strictly increasing. Both $f^p$ and $g^p$ take the form $(\xi,\theta)\mapsto(k\xi,k\theta)$. The conjugacy relation implies that
\[
a(k\xi)=ka(\xi),\qquad v(k\xi)=kv(\xi)+m
\]
for some $m\in\mathbb Z$, since $v(k\xi)-kv(\xi)$ is continuous and integer-valued.

Let $A=\{r_0^k\le|w|\le r_0\}$ be the fundamental annulus and set \[M=\mathrm{GO}(b)\cup
\bigcup_{c\in\Crit(f)\cap\Omega_f}\mathrm{GO}(c).\]
We interpolate $a$ and $v$ on $[\xi_0,k\xi_0]$ while preserving the values of $h$ on $M\cap A$.

If $w_1,w_2\in\inte A$ belong to the same grand orbit, then $f^{pi}(w_1)=f^{pj}(w_2)$ for some $i,j\ge0$, since $U$ has period $p$. As the annuli $f^{pn}(\inte A)$, $n\ge0$, are pairwise disjoint, we have $i=j$ and hence $|w_1|=|w_2|$. Since $M$ is a finite union of grand orbits, $M\cap\inte A$ lies on finitely many concentric circles.

Let $a_1$ and $v_1$ be the piecewise linear interpolants of $a$ and $v$ on $[\xi_0,k\xi_0]$ at the endpoints and at all points $-\log|w|$ for $w\in M\cap\inte A$. For $0\le t\le1$, set
\[
a_t=(1-t)a+ta_1,\qquad v_t=(1-t)v+tv_1
\]
and define $u_t(\xi,\theta)=(a_t(\xi),\theta+v_t(\xi))$. Since each $a_t$ is strictly increasing, $\{u_t\}_{0\le t\le1}$ is an isotopy from $h|_A$ to $u_1$ relative to $\partial A\cup(M\cap A)$. In logarithmic coordinates, $u_1$ is piecewise affine with finitely many orientation-preserving affine pieces. Hence $u_1$ is quasiconformal on $\inte A$.

We extend $a_t$ and $v_t$ to $[\xi_0,+\infty)$ by $a_t(k\xi)=ka_t(\xi)$ and $v_t(k\xi)=kv_t(\xi)+m$. These extensions are continuous since $a_t=a$ and $v_t=v$ at both endpoints of $[\xi_0,k\xi_0]$. As $a_t(k^j\xi_0)=k^ja(\xi_0)\to+\infty$ uniformly in $t$, we set $u_t(0)=0$ in the $w$-coordinate. Thus $\{u_t\}_{0\le t\le1}$ is an isotopy from $\cl{D}$ onto $h(\cl{D})$ satisfying $u_0=h|_{\cl{D}}$ and $u_t\circ f^p=g^p\circ u_t$. Moreover, $u_t=h$ on $M\cap\cl{D}$, since every nonzero point of this set is a forward image under $f^p$ of a point in $M\cap A$.

Since $f^p$ and $g^p$ are locally conformal away from $0$ in these coordinates, $u_1$ has the same quasiconformal bound on all annuli $f^{pj}(A)$, $j\ge0$. By removability of the boundary circles and the isolated point $0$, $u_1$ is quasiconformal on $D$.

Set $D_n=f^{-n}(D)$ for $n\ge0$. Since all critical values of $f^n:D_n\to D$ belong to $M\cap D$, the isotopy $u_t$ agrees with $h$ at these critical values. As in Subsection~\ref{sub:5.1}, we lift $u_t\circ f^n$ through $g^n$ starting at $h|_{D_n}$. Denote the lift by $H_{t,n}:D_n\to h(D_n)$. Then $H_{0,n}=h|_{D_n}$ and $g^n\circ H_{t,n}=u_t\circ f^n$. For $z\in M\cap D_n$, the path $H_{t,n}(z)$ lies in the finite set $g^{-n}(h(f^n(z)))$ and hence is constant. Thus $H_{t,n}=h$ on $M\cap D_n$.

Since $f^p(D)\subset D$, we have $D_n\subset D_{n+p}$. The relation $u_t\circ f^p=g^p\circ u_t$ implies that $H_{t,n}$ and $H_{t,n+p}|_{D_n}$ lift the same homotopy $u_t\circ f^{n+p}$ through $g^{n+p}$ and agree at $t=0$. By uniqueness of lifts off the critical values and continuity, $H_{t,n+p}|_{D_n}=H_{t,n}$. Similarly, $g\circ H_{t,n+1}=H_{t,n}\circ f$ on $D_{n+1}$, since both sides lift $u_t\circ f^{n+1}$ through $g^n$ and agree at $t=0$.

As $\Omega_f=\bigcup_{n\ge0}D_n$ and $D_n\cap D_j=\varnothing$ unless $n\equiv j\pmod p$, the maps $H_{1,n}$ define a conjugacy $H:\Omega_f\to\Omega_g$. By the lifting relation and removability of isolated points, $H$ has the same quasiconformal bound as $u_1$. By construction, $H=h$ on $\mathrm{GO}(b)$. Since the isotopy starts at $h$, we have $H(V)=h(V)$ for every component $V$ of $\Omega_f$.

\smallskip\noindent
\refstepcounter{stepfive}\label{step:5.2.3}%
\textbf{Step \thestepfive. Boundary values on bounded Fatou components.} For each component $V$ of $\Omega_f$, the quasiconformal map $H|_V$ extends homeomorphically to $\cl{V}$ because $V$ and $h(V)$ are Jordan disks. Note that $H=h$ on $V\cap\mathrm{GO}(b)$. To show $H=h$ on $\partial V$, it suffices by continuity to verify that $\partial V\subset\cl{V\cap\mathrm{GO}(b)}$.

We first prove the inclusion for the periodic component $U$. Let $\phi:\D\to U$ be a Riemann map and set $B=\phi^{-1}\circ f^p\circ\phi$ and $\beta=\phi^{-1}(b)$. Then $B$ is a finite Blaschke product of degree at least two. By~\cite[Theorem~2.2(1)]{b8} applied to $f^p$, $B|_{\Sone}$ is topologically conjugate to $z\mapsto z^{\deg B}$. In particular, every open arc of $\Sone$ maps onto $\Sone$ under some iterate of $B$. The iterates of $B$ are therefore not equicontinuous at any point of $\Sone$, so $\Sone\subset J(B)$. By the choice of $b$, the backward orbit of $\beta$ is infinite and lies in $\D$. Montel's theorem implies $J(B)\subset\cl{\bigcup_{n\ge 0}B^{-n}(\beta)}$. As $U$ is a Jordan disk, $\phi$ extends to a homeomorphism from $\cl\D$ onto $\cl{U}$. For each $n\ge 0$, we have $\phi(B^{-n}(\beta))=U\cap f^{-pn}(b)\subset U\cap\mathrm{GO}(b)$. Thus $\partial U\subset\cl{U\cap\mathrm{GO}(b)}$.

Now suppose that $V\ne U$. Choose $j\ge 1$ such that $f^j(V)=U$ and fix $z\in\partial V$. Since $f^j(z)\in\partial U$, there are points $w_n\in U\cap\mathrm{GO}(b)$ such that $w_n\to f^j(z)$.

We can choose preimages of $w_n$ in $V$ that converge to $z$. Indeed, in Riemann coordinates the map $f^j:V\to U$ is a finite Blaschke product, which is locally univalent on $\Sone$. As the Riemann maps extend homeomorphically to the boundaries, $f^j$ maps a neighborhood of $z$ in $\cl{V}$ homeomorphically onto a neighborhood of $f^j(z)$ in $\cl{U}$. For all sufficiently large $n$, the inverse of this restriction sends $w_n$ to a point $z_n\in V$, and $z_n\to z$. As $f^j(z_n)=w_n\in\mathrm{GO}(b)$, we also have $z_n\in\mathrm{GO}(b)$. This proves the inclusion for $V$ and hence $H=h$ on $\partial V$.

\smallskip\noindent
\refstepcounter{stepfive}\label{step:5.2.4}%
\textbf{Step \thestepfive. The global conjugacy.} As in the proof of Lemma~\ref{lem:5.1}, normalize the B\"ottcher coordinates so that $\Phi_g\circ h\circ\Phi_f^{-1}$ extends to the identity on $\Sone$. On the basin of infinity, set $H=\Phi_g^{-1}\circ\Phi_f$ and $H(\infty)=\infty$. By local connectivity, this conformal conjugacy extends continuously to $J(f)$ and agrees there with $h$.

Apply Steps~\ref{step:5.2.1}--\ref{step:5.2.3} to each cycle of bounded Fatou components and set $H=h$ on $J(f)$. For each cycle, the construction yields a uniform quasiconformal bound on all components that eventually enter the cycle. Since there are only finitely many such cycles and $H$ is conformal on the basin of infinity, there exists a constant $K\ge 1$ such that $H|_V$ is $K$-quasiconformal for every Fatou component $V$ of $f$.

To check continuity at $x\in J(f)$, it suffices to consider $z_j\to x$ where $z_j\in V_j$ and the $V_j$ are pairwise distinct bounded Fatou components. By local connectivity of $J(g)$ and \cite[Theorem~4.4]{b32},
\[
 |H(z_j)-h(z_j)|\le\diam h(V_j)\longrightarrow 0.
\]
Thus $H(z_j)\to h(x)=H(x)$. The continuous bijection $H:\Chat\to\Chat$ is a homeomorphism. As $H$ is conformal near infinity, it preserves orientation. By construction, $H\circ f=g\circ H$.
\end{proof}

\section{Invariant line fields and rigidity}\label{sec:6}

In this section, we prove Theorem~\ref{thm:1.3}, complete the proof of Theorem~\ref{thm:1.2} and deduce Corollary~\ref{cor:1.2}.

\subsection{Absence of invariant line fields}\label{sub:6.1}

The proofs of Theorems~\ref{thm:1.2} and~\ref{thm:1.3} use the same partition of the Julia set and the same return maps.

Let $f$ satisfy the hypotheses of Theorem~\ref{thm:1.1} and let $\ft=f^m$ be the iterate chosen in the proof of Theorem~\ref{thm:1.1}. Set $J=J(\ft)=J(f)$. We use the puzzle for $\ft$ constructed in that proof. By Proposition~\ref{prop:3.1}, every end of this puzzle is a singleton.

Let $\mathcal C$ be the set of recurrent critical points of $\ft$ in $J$. Following Section~\ref{sec:3}, we partition $J$ into three sets.
\[
\begin{aligned}
 J_1&=\{x\in J\mid x\text{ is preperiodic under }\ft\}\cup
       \bigcup_{n\ge0}\ft^{-n}(\Crit(\ft)\cap J),\\
 J_2&=\{x\in J\setminus J_1\mid e(x)\text{ satisfies the bounded degree condition \eqref{eq:3.1} for }\ft\},\\
 J_3&=J\setminus(J_1\cup J_2).
\end{aligned}
\]
The set $J_1$ is countable. For $x\in J\setminus J_1$, the end $e(x)=\{x\}$ is wandering and hence primitive. By Lemma~\ref{lem:3.6}, for each $x\in J_3$ there exists $c\in\Crit(\ft)$ such that $e(x)\to e(c)$ and $e(c)\to e(c)$. By~\eqref{eq:3.3}, we have $c\in\omega_{\ft}(x)\cap\omega_{\ft}(c)$. Thus $\omega_{\ft}(x)$ contains a point of $\mathcal C$.

\begin{lemma}\label{lem:6.1}
For each $x\in J_2$, there exist a puzzle piece $P$, a compact set $L\subset P$, integers $n_j\to\infty$, and puzzle pieces $D_j\ni x$ such that $\diam D_j\to0$ and
\[
 \ft^{n_j}:D_j\longrightarrow P\quad\text{is proper of degree at most }\Delta_x,
 \qquad \ft^{n_j}(x)\in L,
\]
where $\Delta_x$ is independent of $j$.

Moreover, no point of $J_2$ is a density point of $J$. In particular, $\operatorname{area}(J_2)=0$.
\end{lemma}

\begin{proof}
Fix $x\in J_2$. By the definition of the bounded degree condition~\eqref{eq:3.1}, there exist a puzzle piece $P_{N_0}$, integers $t_j\to\infty$, and a constant $\Delta<\infty$ such that
\[
 \ft^{t_j}:P_{N_0+t_j}(x)\longrightarrow P_{N_0}\quad\text{is proper of degree at most }\Delta.
\]
Passing to a subsequence, we may assume that $\ft^{t_j}(x)\to\xi\in\cl{P_{N_0}}\cap J$.

If $\xi\in P_{N_0}$, choose a compact neighborhood $L\subset P_{N_0}$ of $\xi$. Then $\ft^{t_j}(x)\in L$ for all sufficiently large $j$. In this case, take $n_j=t_j$, $D_j=P_{N_0+t_j}(x)$, $P=P_{N_0}$, and $\Delta_x=\Delta$.

If $\xi\in\partial P_{N_0}$, then $\xi\in Z_\infty$ by \ref{P6}. Hence $z=\ft^b(\xi)\in Z$ for some $b\ge0$. Fix a sufficiently large $N>N_0$ and take $M>N$ as in Lemma~\ref{lem:3.5}. As $\ft^b(\ft^{t_j}(x))\to z$ and there are only finitely many puzzle pieces of depth $M$, we have $z\in\partial P_M(\ft^{t_j+b}(x))$ for all sufficiently large $j$.

Applying Lemma~\ref{lem:3.5} as in the proof of Proposition~\ref{prop:3.2} and passing to a further subsequence, we obtain fixed puzzle pieces $Q\Subset P_N$ and integers $s_j\ge0$ such that $\ft^{t_j+b+s_j}(x)\in Q$. Set $n_j=t_j+b+s_j$. By~\eqref{eq:3.2},
\[
\ft^{n_j}:P_{N+n_j}(x)\longrightarrow P_N
\quad\text{is proper of degree at most }\Delta(\deg\ft)^b.
\]
In this case, take $D_j=P_{N+n_j}(x)$, $P=P_N$, $L=\cl Q$ and $\Delta_x=\Delta(\deg\ft)^b$.

In both cases, the depths of $D_j$ tend to infinity. By~\eqref{eq:3.3}, we have $\diam D_j\to0$.

We now show that $x$ is not a density point of $J$. Choose Riemann maps $\phi_j:\D\to D_j$ and $\psi:P\to\D$ such that $\phi_j(0)=x$. Then $B_j=\psi\circ\ft^{n_j}\circ\phi_j$ is a finite Blaschke product of degree at most $\Delta_x$, and $B_j(0)\in\psi(L)\Subset\D$.

Passing to a subsequence, we may assume that all $B_j$ have the same degree and that their zeros, counted with multiplicity, converge in $\cl{\D}$ and their unimodular factors converge in $\Sone$. Since the product of the moduli of the zeros of $B_j$ equals $|B_j(0)|$ and is bounded away from $1$, at least one zero converges to a point of $\D$. Each Blaschke factor whose zero tends to $\Sone$ converges locally uniformly in $\D$ to a constant of modulus one. Therefore $B_j$ converges locally uniformly in $\D$ to a nonconstant finite Blaschke product $B_*$.

Since $\psi^{-1}\circ B_*$ is open and $J$ is closed with empty interior, there exists a disk $U\Subset\D$ such that $\psi^{-1}(B_*(\cl U))\cap J=\varnothing$. By local uniform convergence, $\ft^{n_j}(\phi_j(U))\cap J=\varnothing$ for all sufficiently large $j$. The complete invariance of $J$ implies that $\phi_j(U)\cap J=\varnothing$.

Set $\rho_j=|\phi_j'(0)|$. By Cauchy's estimate, $\rho_j\le\diam D_j\to0$. Choose $0<r<1$ such that $\cl U\subset r\D$. By Koebe's distortion theorem on $r\D$, there exist constants $C_1,C_2>0$, independent of $j$, such that
\[
 \phi_j(U)\subset B(x,C_2\rho_j),\qquad \operatorname{area}(\phi_j(U))\ge C_1\rho_j^2.
\]
Consequently, for all sufficiently large $j$,
\[
 \frac{\operatorname{area}(B(x,C_2\rho_j)\setminus J)}{\operatorname{area}(B(x,C_2\rho_j))}
 \ge\frac{C_1}{\pi C_2^2}>0.
\]
Thus $x$ is not a density point of $J$. Since $x\in J_2$ is arbitrary and $J_2\subset J$, the Lebesgue density theorem implies that $\operatorname{area}(J_2)=0$.
\end{proof}

We now turn to $J_3$. For each $c\in\mathcal C$, set $ X_c=\{x\in J_3\mid c\in\omega_{\ft}(x)\}. $ Then $J_3=\bigcup_{c\in\mathcal C}X_c$. We show that, whenever $X_c\ne\varnothing$, a single restriction of the first return map to a puzzle piece containing $c$ suffices for all points in $X_c$.

\begin{lemma}\label{lem:6.2}
Let $c\in\mathcal C$ with $X_c\ne\varnothing$. There exists a strictly nice puzzle piece $Q\ni c$ whose first return map under $\ft$, restricted to finitely many of its return domains, defines a generalized polynomial-like map $ T_c:\mathcal D=\bigcup_{i=1}^k D_i\longrightarrow Q $ with the following properties.
\begin{enumerate}
\item The disks $D_i\Subset Q$ have pairwise disjoint closures, $c\in\Crit(T_c)\cap K(T_c)$, and $K(T_c)\subset J$ is totally disconnected.
\item The set $M_c=\omega_{T_c}(c)$ is minimal and $T_c(\Crit(T_c))\subset M_c$.
\item For every $x\in X_c$, there exists $j\ge0$ such that $y=\ft^j(x)\in K(T_c)$ and $c\in\omega_{T_c}(y)$.
\end{enumerate}
\end{lemma}

\begin{proof}
No critical point in $J$ is periodic. Since $c$ is recurrent, it is not preperiodic. Thus $e(c)=\{c\}$ is a combinatorially recurrent wandering primitive end.

Fix $x\in X_c$ and set $\Lambda=\omega_{\ft}(x)$. We show that $\Lambda$ is minimal. Let $P$ be a puzzle piece that intersects $\Lambda$. The orbit of $x$ visits $P$ infinitely often. Since $x\in J_3$, the gaps between successive visits are bounded by Lemma~\ref{lem:3.8}. For $z\in\Lambda$, choose $n_i\to\infty$ such that $\ft^{n_i}(x)\to z$. Passing to a subsequence, we can fix $t\ge1$ such that $\ft^{n_i+t}(x)\in P$ for every $i$. Hence $\ft^t(z)\in\cl P$.

Applying this to the pieces $P_n(c)$ and using~\eqref{eq:3.3}, we see that the closure of the orbit of every $z\in\Lambda$ contains $c$. Thus $\Lambda$ contains no preperiodic point and is disjoint from all puzzle boundaries by \ref{P6}. It follows that $\ft^t(z)\in P$. By~\eqref{eq:3.3}, the orbit of every $z\in\Lambda$ is dense in $\Lambda$. This proves minimality. Since $c\in\Lambda$, we have $\Lambda=\omega_{\ft}(c)=:\Omega$ for every $x\in X_c$.

By~\eqref{eq:3.3} and compactness, finitely many puzzle pieces disjoint from $\Crit(\ft)\setminus\Omega$ cover $\Omega$. By \ref{P3}, every sufficiently deep puzzle piece that intersects $\Omega$ lies in one of them. By Lemma~\ref{lem:3.9}, we can choose a strictly nice puzzle piece $Q\ni c$ of sufficiently large depth such that $\partial Q\cap\orb_{\ft}(a)=\varnothing$ for every $a\in\Crit(\ft)$.

Let $D_1,\ldots,D_k$ be all the first return domains of $Q$ that intersect $\Omega$. Since the orbit of $x$ visits each of them, there are only finitely many by Lemma~\ref{lem:3.8}. Let $T=T_c$ be the restriction of the first return map to their union. For each $i$, let $k_i$ be the return time of $D_i$ under $\ft$. Then $T|_{D_i}=\ft^{k_i}|_{D_i}=f^{mk_i}|_{D_i}$. By Lemma~\ref{lem:3.9}, the disks $D_i\Subset Q$ have pairwise disjoint closures. Thus $T$ is a generalized polynomial-like map of finite type.

Since the orbit of every point of $K(T)$ visits $Q$ infinitely often under $\ft$, whereas every point of $ F(\ft)$ eventually leaves $Q$ permanently, we have $K(T)\subset J$. By Subsection~\ref{sub:3.2}, for each $z\in K(T)$ the pieces $P_n^T(z)$ form a nested sequence of puzzle pieces of $\ft$ of depths tending to infinity. Thus~\eqref{eq:3.3} implies that
\begin{equation}\label{eq:6.1}
 \diam P_n^T(z)\longrightarrow0\qquad\text{for every }z\in K(T).
\end{equation}
Since the component of $K(T)$ containing $z$ lies in $P_n^T(z)$ for every $n\ge0$, $K(T)$ is totally disconnected.

Since $\Omega$ is disjoint from $\partial Q$, the set $M=\Omega\cap Q$ is relatively open and closed in $\Omega$. The first return map on $M$ is the restriction of $T$ to $M$. By minimality of $\Omega$, the successive returns of every point of $M$ are dense in $M$. Hence $T|_M$ is minimal, $T(M)=M$ and $M=\omega_T(c)=M_c$. In particular, $c\in\Crit(T)\cap K(T)$.

Let $a\in\Crit(T)\cap D_i$. Then $b=\ft^j(a)\in\Crit(\ft)$ for some $0\le j<k_i$. Since $D_i$ intersects $\Omega$ and $\ft(\Omega)=\Omega$, the piece $\ft^j(D_i)$ intersects $\Omega$. Its depth exceeds that of $Q$. By the choice of $Q$, $b\in\Omega$. Hence $T(a)=\ft^{k_i-j}(b)\in M$.

Finally, take any $x\in X_c$. We have shown that $\omega_{\ft}(x)=\Omega$. The orbit of $x$ visits $Q$ infinitely often and visits only finitely many of its first return domains by Lemma~\ref{lem:3.8}. If it visits one of these domains infinitely often, the closure of that domain intersects $\Omega$. Its boundary is disjoint from $\Omega$, so the domain itself intersects $\Omega$. Thus all sufficiently late visits to $Q$ lie in $\bigcup_i D_i$. Starting at any such visit $y=\ft^j(x)$, we have $y\in K(T)$. Since $c\in Q\cap\omega_{\ft}(x)$, we also have $c\in\omega_T(y)$.
\end{proof}

\begin{proof}[Proof of Theorem~\ref{thm:1.3}]
Suppose that $J$ carries an $f$-invariant line field $\mu$. Let $N$ be a set of area zero containing the critical points of $f$ and all points where the defining conditions on $\mu$ or the identity $f^*\mu=\mu$ fail. The set $ N_*=\bigcup_{i,j\ge0}f^{-i}(f^j(N)) $ is completely invariant and has area zero, since nonconstant holomorphic maps preserve sets of area zero under both images and preimages. Redefine $\mu$ to be zero on $N_*$. Then $E=\{z\in J\mid |\mu(z)|=1\}$ is completely invariant and has positive area. The invariance identity holds at every point of $E$.

As $J_1$ is countable and $J_2$ has area zero by Lemma~\ref{lem:6.1}, we have $\operatorname{area}(E\cap J_3)>0$. By Lemma~\ref{lem:6.2}(iii) and complete invariance of $E$,
\[
 E\cap J_3\subset
 \bigcup_{\substack{c\in\mathcal C\\X_c\ne\varnothing}}\ \bigcup_{j\ge0}
 \ft^{-j}\bigl(E\cap K(T_c)\bigr).
\]
It follows that there exists $c\in\mathcal C$ with $X_c\ne\varnothing$ such that the set $A=E\cap K(T)$ has positive area, where $T=T_c$.

By Lemma~\ref{lem:6.2}, $T$ is a generalized polynomial-like map of finite type. By Lyubich's generalized straightening theorem~\cite[\S3.5]{L}, $T$ is hybrid equivalent to a polynomial $p$. Let $\phi$ be a hybrid conjugacy. Thus $\phi(K(T))=K(p)$ and $\phi_{\bar z}=0$ almost everywhere on $K(T)$. Since $c\in\Crit(T)\cap K(T)$, the degree of $p$ is at least two. As $K(T)$ is totally disconnected, $K(p)=J(p)$ is a Cantor set.

Note that each branch of $T$ is a restriction of an iterate of $f$. Since $E$ is completely invariant under $f$ and $T^{-1}(K(T))=K(T)$, we have $T^{-1}(A)=A$ in the domain of $T$. Since $K(p)$ is completely invariant and $\phi$ conjugates $T$ to $p$ on $K(T)$, we have $p^{-1}(\phi(A))=\phi(A)$. Moreover, $\phi(A)$ has positive area since $\phi^{-1}$ is quasiconformal. Define
\[
 \nu(\phi(z))=\mu(z)\frac{\phi_z(z)}{\cl{\phi_z(z)}}
 \quad\text{for almost every }z\in A
\]
and set $\nu=0$ off $\phi(A)$.

Since $\phi$ is quasiconformal, $\phi_z\ne0$ almost everywhere. By the hybrid property of $\phi$ and the chain rule,
\[
 \phi_z(T(z))T'(z)=p'(\phi(z))\phi_z(z)
 \quad\text{for almost every }z\in A.
\]
Together with $T^*\mu=\mu$ on $A$, this implies that $p^*\nu=\nu$ almost everywhere on $\phi(A)$. By the complete invariance of $\phi(A)$, the same equality holds almost everywhere on $\Chat$. Thus $\nu$ is an invariant line field on $J(p)$, contrary to the theorem of Yin and Zhai~\cite[Theorem~1]{YZ}.
\end{proof}

\subsection{Quasiconformal and affine rigidity}\label{sub:6.2}
We retain the notation of Subsection~\ref{sub:6.1}. Proposition~\ref{prop:5.2} provides a uniform quasiconformal bound on the Fatou components. We now use Lemmas~\ref{lem:6.1} and~\ref{lem:6.2} to control the eccentric distortion on the Julia set.

\begin{proposition}\label{prop:6.1}
Let $f$ and $g$ satisfy the hypotheses of Theorem~\ref{thm:1.2}. Let $h$ be a topological conjugacy from $f$ to $g$. Then there exists a quasiconformal conjugacy $H$ from $f$ to $g$ such that $H=h$ on $J(f)$. If there is a $K\ge1$ such that $h|_U$ is $K$-quasiconformal for every Fatou component $U$ of $f$, then $h$ is quasiconformal on $\Chat$.
\end{proposition}

For a nonempty bounded open set $D\subset\C$, define its eccentricity by
\[
 \ecc(D)=\inf\{M\ge1\mid B(a,r)\subset D\subset B(a,Mr)\text{ for some }a\in D,\ r>0\}.
\]
Equivalently, $\ecc(D)=\inf_{a\in D}\Shape(D,a)$, where $\Shape(D,a)=\sup_{z\in\partial D}|z-a|/\dist(a,\partial D)$. For a homeomorphism $H:\C\to\C$, the eccentric distortion of $H$ at $x\in\C$ is
\[
 E_H(x)=\inf\left\{M\ge1\,\middle|\,
 \begin{array}{@{}l@{}}
 \text{there exist open sets }D_j\ni x\text{ such that }\diam D_j\to0\\
 \text{and }\max\{\ecc(D_j),\ecc(H(D_j))\}\le M\text{ for all }j\ge1
 \end{array}\right\}.
\]

We use the following special case of Ntalampekos' criterion.

\begin{ntacriterion}[{\cite[Theorem~1.3]{b27}}] Let $H:\C\to\C$ be a homeomorphism and let $J_1,J_2\subset\C$ be sets such that $J_1$ is countable and either $\operatorname{area}(J_2)=0$ or $\operatorname{area}(H(J_2))=0$. Suppose that there exists a constant $M\ge1$ such that
\[
 \begin{aligned}
 E_H(x)&\le M &&\text{for every }x\in\C\setminus(J_1\cup J_2),\\
 E_H(x)&<\infty &&\text{for every }x\in J_2.
 \end{aligned}
\]
Then $H$ is $K$-quasiconformal on $\C$, where $K$ depends only on $M$.
\end{ntacriterion}

We also use the invariance of eccentric distortion under conformal changes of coordinates. Let $\phi$ and $\psi$ be conformal near $x$ and $H(x)$, respectively. Then
\[
 E_{\psi\circ H\circ\phi^{-1}}(\phi(x))=E_H(x).
\]
To see this, let $D_j$ be open neighborhoods of $x$ such that $\diam D_j\to0$. Since $\phi$ is conformal near $x$, we have
\[
 |\phi(z)-\phi(w)|=(1+o(1))|\phi'(x)|\,|z-w|
\]
uniformly for $z,w\in\cl{D_j}$ as $j\to\infty$. It follows that $\ecc(\phi(D_j))=(1+o(1))\ecc(D_j)$. The same estimate holds for $\psi$ on $H(D_j)$ and for the inverse maps. The equality now follows from the definition of eccentric distortion.

\begin{lemma}\label{lem:6.3}
	Let $f$ and $g$ satisfy the hypotheses of Theorem~\ref{thm:1.2} and let $H$ be a topological conjugacy from $f$ to $g$. Let $c\in\mathcal C$ with $X_c\ne\varnothing$ and let $T=T_c$ be as in Lemma~\ref{lem:6.2}. There exist a constant $C_c>0$ and a nested sequence of puzzle pieces $I_n$ of $T$ containing $c$, of depths tending to infinity, such that for every first entry or first return domain $D$ of $T$ to $I_n$,
	\[
	\max\{\ecc(D),\ecc(H(D))\}\le C_c.
	\]
\end{lemma}

\begin{proof}
	Set $M=M_c$, $\gt=g^m$ and $\widehat T=H\circ T\circ H^{-1}$. Since $H\circ\ft=\gt\circ H$, each branch of $\widehat T$ is a restriction of an iterate of $\gt$ and hence is holomorphic.
	
	Since $\mathcal D\Subset Q$ and each branch of $T$ is proper, every puzzle piece of $T$ of positive depth is compactly contained in its parent. By Lemma~\ref{lem:6.2}(ii), all critical values of $T$ belong to $M$ and hence are disjoint from puzzle boundaries. As in the proof of Lemma~\ref{lem:3.9}, distinct puzzle pieces of the same depth have disjoint closures.
	
	To apply the KSS nest construction, we first restrict $T$ to a neighborhood of $M$. Let $\mathcal V$ and $\mathcal U$ be the unions of the puzzle pieces of $T$ of depths $n_0$ and $n_0+1$, respectively, that intersect $M$. By~\eqref{eq:6.1} and compactness of $M$, we can choose $n_0$ so large that $\mathcal V\cap(\Crit(T)\setminus M) =\varnothing$ and each component of $\mathcal V$ contains at most one critical point of $T$. Set $S=T|_{\mathcal U}:\mathcal U\to\mathcal V$. Then $\mathcal U\Subset\mathcal V$, and each component of $\mathcal U$ maps properly onto a component of $\mathcal V$. Since $T(M)=M$, the map $S$ is onto and $S(M)=M$. Moreover, $c\in\Crit(S)\subset M$. Each puzzle piece of $S$ of depth $n$ is a puzzle piece of $T$ of depth $n+n_0$.
	
	We verify the hypothesis of recurrence in~\cite[\S2]{PQRTY}. By minimality of $M$, the orbit of each critical point of $S$ visits every critical puzzle piece infinitely often. For each $a\in\Crit(S)$, the zeroth column is the only full column of the color of $a$ in its tableau. Indeed, any other such column implies that $S^k(a)\in\bigcap_{n\ge0}P_n^S(a)=\{a\}$ for some $k\ge1$ by~\eqref{eq:6.1}, whereas $M$ contains no periodic point.
	
	Let $W$ be a successor of a critical puzzle piece $P$ of $S$. Then $S^q:W\to P$ is proper for some $q\ge1$, and each critical color occurs at most twice along the corresponding diagonal. Hence
	\[
	\deg(S^q|_W)\le\prod_{a\in\Crit(S)}(\deg_a S)^2.
	\]
	By Subsection~\ref{sub:3.2}, $W$ and $P$ are puzzle pieces of $\ft$, and $S^q|_W$ is a restriction of an iterate of $\ft$. Thus $W$ is a pullback of $P$ of uniformly bounded degree. Fix $x\in X_c$. By the proof of Lemma~\ref{lem:6.2}, $M\subset\omega_{\ft}(x)$. Since $W$ contains a critical point of $S$ and $\Crit(S)\subset M$, the orbit of $x$ visits $W$. By Lemma~\ref{lem:3.8}, $P$ has only finitely many successors.
	
	Thus $S$ satisfies the hypothesis of recurrence. The same holds for $\widehat S=H\circ S\circ H^{-1}$ by conjugacy.
	
	We now apply the KSS nest construction in~\cite[\S4.6]{PQRTY} to $S$ at $c$. We start with the depth-zero puzzle piece of $S$ containing $c$ and take $\tau=b+2$, where $b=\#\Crit(S)$. Write $I_n^-,I_n,I_n^+$ for $K_n^-,K_n,K_n'$ in the notation of~\cite{PQRTY}. After omitting finitely many initial terms, we obtain nested puzzle pieces $c\in I_n^-\Subset I_n\Subset I_n^+$ of depths tending to infinity. By the claim in the proof of Theorem~2.1 and Corollary~4.7 of~\cite{PQRTY}, there exists $\delta>0$ such that
	\begin{equation}\label{eq:6.2}
		\Mod(I_n^+\setminus\cl{I_n})\ge\delta,\qquad
		\Mod(I_n\setminus\cl{I_n^-})\ge\delta.
	\end{equation}
	By~\cite[Proposition~3.2(a)]{PQRTY}, there are integers $p_n\ge1$ and a constant $\Delta_0$ such that
	\[
	T^{p_n}:I_{n+1}\longrightarrow I_n
	\quad\text{is proper of degree at most }\Delta_0.
	\]
	Here $T^{p_n}|_{I_{n+1}}=S^{p_n}|_{I_{n+1}}$. Both annuli in~\eqref{eq:6.2} are disjoint from the critical orbits of $S$ by~\cite[\S4.6, Corollary~4.7]{PQRTY}. Since the orbit of $c$ is dense in $M$ and the puzzle boundaries are disjoint from $M$, we have $I_n^+\cap M\subset I_n^-$.
	
	The construction depends only on the tableau and the order of visits to puzzle pieces. Thus the corresponding nest for $\widehat S$ consists of $H(I_n^-),H(I_n),H(I_n^+)$. The degree bound and the inclusion $H(I_n^+)\cap H(M)\subset H(I_n^-)$ follow by conjugacy. Applying the modulus estimates to $\widehat S$ as well and decreasing $\delta$ if necessary, we obtain \eqref{eq:6.2} for both nests.
	
	Let $B^+$ be a component of $T^{-q}(I_n^+)$, $q\ge1$, and set $B=B^+\cap T^{-q}(I_n)$. By Lemma~\ref{lem:6.2}(ii) and the invariance of $M$, all critical values of $T^q:B^+\to I_n^+$ belong to $I_n^+\cap M\subset I_n^-$. Consequently,
	\begin{equation}\label{eq:6.3}
		\begin{gathered}
			B\text{ is connected},\\
			\deg(T^q:B\to I_n)=\deg(T^q:B^+\to I_n^+).
		\end{gathered}
	\end{equation}
	Indeed, let $d=\deg(T^q:B^+\to I_n^+)$ and let $k$ be the number of components of $B$. By the Riemann--Hurwitz formula, the total critical multiplicities in $B^+$ and $B$ are $d-1$ and $d-k$, respectively. Since all critical points of $T^q$ in $B^+$ belong to $B$, we have $k=1$.
	
	We now show that $\Shape(I_n,c)$ is uniformly bounded. Set $z_n=T^{p_n}(c)$. Since $c\in I_{n+1}\cap M$, we have $z_n\in I_n\cap M\subset I_n^-$. The second inequality in~\eqref{eq:6.2} bounds the hyperbolic diameter of $I_n^-$ in $I_n$ uniformly in $n$. By Koebe's distortion theorem, $\dist(z_n,\partial I_n)$ and $\dist(c,\partial I_n)$ are comparable, so $\Shape(I_n,z_n)\le C_1\Shape(I_n,c)$. The map $T^{p_n-1}:T(I_{n+1})\to I_n$ has degree at most $\Delta_0$ and, by~\eqref{eq:6.3}, extends to a proper map of the same degree onto $I_n^+$. For $p_n=1$ we take the identity. By~\eqref{eq:6.2} and~\cite[Theorem~1.4]{b16},
	\[
	\Shape(T(I_{n+1}),T(c))
	\le C_2\Shape(I_n,z_n)
	\le C_1C_2\Shape(I_n,c).
	\]
	Let $e=\deg_cT\ge2$. Since $\diam I_{n+1}\to0$, for all sufficiently large $n$ we have
	\[
	C_3^{-1}|w-c|^e\le |T(w)-T(c)|\le C_3|w-c|^e
	\qquad (w\in\cl{I_{n+1}}).
	\]
	As $T$ maps $\partial I_{n+1}$ onto $\partial T(I_{n+1})$, we obtain
	\[
	\Shape(I_{n+1},c)^e
	\le C_3^2\Shape(T(I_{n+1}),T(c))
	\le C_4\Shape(I_n,c).
	\]
	Since $e\ge2$, the sequence $\Shape(I_n,c)$ is uniformly bounded. Applying the same argument to $\widehat T$, we obtain
	\[
	\max\{\Shape(I_n,c),\Shape(H(I_n),H(c))\}\le C_5.
	\]
	
	Finally, let $D$ be a first entry or first return domain of $T$ to $I_n$ and let $r$ be the corresponding time. By nesting and the choice of $r$, the pieces $T^j(D)$, $0\le j<r$, are pairwise disjoint. Hence $\deg(T^r|_D)\le\prod_{a\in\Crit(T)}\deg_aT$. By~\eqref{eq:6.3}, $T^r:D\to I_n$ extends to a proper map of the same degree onto $I_n^+$. The same holds for the corresponding map on $H(D)$. Choose $u\in D$ such that $T^r(u)=c$. Applying~\cite[Theorem~1.4]{b16} to both maps and using \eqref{eq:6.2} and the shape bounds above, we obtain
	\[
	\max\{\Shape(D,u),\Shape(H(D),H(u))\}\le C_c,
	\]
	where $C_c$ is independent of $n$ and $D$. This proves the lemma.
\end{proof}

\begin{proof}[Proof of Proposition~\ref{prop:6.1}]
By Theorem~\ref{thm:1.1} and Proposition~\ref{prop:5.2}, there is a topological conjugacy $H$ from $f$ to $g$ such that $H=h$ on $J(f)$ and $H|_U$ is $K$-quasiconformal for every Fatou component $U$ of $f$, where $K$ is independent of $U$. If $h$ already satisfies this condition, take $H=h$.

Set $\gt=g^m$. Then $H\circ\ft=\gt\circ H$. For each $x\in F(f)\cap\C$, the map $H$ is $K$-quasiconformal in a neighborhood of $x$. By local quasisymmetry, $\Shape(H(B(x,r)),H(x))\le C(K)$ for all sufficiently small $r>0$, where $C(K)$ depends only on $K$. Since $\ecc(B(x,r))=1$, we obtain $E_H(x)\le C(K)$.

Recall that $J=J_1\cup J_2\cup J_3$, where $J_1$ is countable and $\operatorname{area}(J_2)=0$ by Lemma~\ref{lem:6.1}. By Ntalampekos' criterion above, it remains to prove that $E_H$ is finite at each point of $J_2$ and uniformly bounded on $J_3$.

\smallskip
\noindent\textbf{Points in $J_2$.} Fix $x\in J_2$ and let $P,L,n_j,D_j$ and $\Delta_x$ be as in Lemma~\ref{lem:6.1}. The proper maps $\ft^{n_j}:D_j\to P$ and $\gt^{n_j}:H(D_j)\to H(P)$ have the same degree, at most $\Delta_x$. \par\nopagebreak Choose a Riemann map $\psi:P\to\D$ and $0<r<1$ such that $L\subset W:=\psi^{-1}(r\D)\Subset P$. Set $D_j'=\Comp_x\ft^{-n_j}(W)$. Then $D_j'\Subset D_j$ and $H(D_j')=\Comp_{H(x)}\gt^{-n_j}(H(W))$. By the maximum principle applied to $\psi\circ\ft^{n_j}$ on $D_j$, the domain $D_j'$ is simply connected.

Since $\ft^{n_j}(x)\in L$ and $\gt^{n_j}(H(x))\in H(L)$, the shapes of $W$ and $H(W)$ at these points are uniformly bounded. The annuli $P\setminus\cl{W}$ and $H(P)\setminus\cl{H(W)}$ have fixed positive moduli. By~\cite[Theorem~1.4]{b16},
\[
 \max\{\Shape(D_j',x),\Shape(H(D_j'),H(x))\}\le C_x
\]
for some $C_x$ independent of $j$. Since $\diam D_j'\le\diam D_j\to0$, we have $E_H(x)\le C_x$.

\smallskip
\noindent\textbf{Points in $J_3$.} Fix $x\in J_3$ and choose $c\in\mathcal C\cap\omega_{\ft}(x)$. By Lemma~\ref{lem:6.2}(iii), for some $t\ge0$, we have $y=\ft^t(x)\in K(T_c)$ and $c\in\omega_{T_c}(y)$. Since $x\notin J_1$, the orbit of $x$ under $\ft$ contains no critical point of $\ft$. As $H$ preserves local degrees, the maps $\ft^t$ and $\gt^t$ are conformal near $x$ and $H(x)$, respectively. The relation $H\circ\ft^t=\gt^t\circ H$ and the conformal invariance of eccentric distortion proved above imply that $E_H(x)=E_H(y)$.

Let $I_n$ be as in Lemma~\ref{lem:6.3}. Since $c\in\omega_{T_c}(y)$, the orbit of $y$ under $T_c$ enters $I_n$. Let $W_n$ be the first entry or first return domain of $T_c$ to $I_n$ containing $y$. The corresponding domain for $H(I_n)$ under $H\circ T_c\circ H^{-1}$ is $H(W_n)$. By Lemma~\ref{lem:6.3}, $ \max\{\ecc(W_n),\ecc(H(W_n))\}\le C_c$. The pieces $W_n$ contain $y$ and their depths exceed those of $I_n$. Hence $\diam W_n\to0$ by~\eqref{eq:6.1}. By the definition of eccentric distortion, $E_H(x)=E_H(y)\le C_c$. Since there are only finitely many such $c$, the bound is uniform on $J_3$.

It follows that $H$ is quasiconformal on $\C$ and hence on $\Chat$.
\end{proof}

\begin{proof}[Proof of Theorem~\ref{thm:1.2}]
By Proposition~\ref{prop:5.1}, (i) implies (ii). By Proposition~\ref{prop:6.1}, (ii) implies (iii). Suppose that (iii) holds and let $H$ be a quasiconformal conjugacy from $f$ to $g$. Choose a fundamental set $\mathcal D_f$ for $f$ as in Subsection~\ref{sub:5.1} and set $\mathcal D_g=H(\mathcal D_f)$. Then $\mathcal D_g$ satisfies~\eqref{eq:1.1} for $g$ by conjugacy. For every attracting or superattracting periodic Fatou component $B$ of $f$, we have
\[
 \mathcal D_g\cap H(B)=H(\mathcal D_f\cap B)\Subset H(B).
\]
Since $H$ preserves the period and type of each periodic Fatou component, $\mathcal D_g$ is a fundamental set of $g$. Taking $h_0=h_1=H$, we obtain (i).
\end{proof}

\begin{proof}[Proof of Corollary~\ref{cor:1.2}]
(i) By Proposition~\ref{prop:6.1}, $h$ is quasiconformal on $\Chat$. Since $h\circ f=g\circ h$ and both $f$ and $g$ are holomorphic, the Beltrami coefficient of $h$ satisfies $f^*\mu_h=\mu_h$ almost everywhere. Moreover, $\mu_h$ vanishes on $ F(f)$ by hypothesis. Set $E=\{z\in J(f)\mid\mu_h(z)\ne0\}$. If $\operatorname{area}(E)>0$, define $\nu=\mu_h/|\mu_h|$ on $E$ and $\nu=0$ elsewhere. Then $f^*\nu=\nu$ almost everywhere, so $J(f)$ carries an $f$-invariant line field, contrary to Theorem~\ref{thm:1.3}. It follows that $\mu_h=0$ almost everywhere on $\Chat$. Therefore $h$ is conformal on $\Chat$. As $h$ fixes infinity, it is affine.

(ii) By Proposition~\ref{prop:5.1}, there exists a topological conjugacy $h$ from $f$ to $g$ such that $h=h_0$ on $P_f\cup\mathcal D_f$. For every $n\ge0$,
\[
 g^n\circ h=h\circ f^n=h_0\circ f^n\quad\text{on } f^{-n}(\mathcal D_f).
\]
Let $z\in f^{-n}(\mathcal D_f)$ and suppose that $g^n$ is locally univalent at $h(z)$. Let $\varphi$ be the local inverse of $g^n$ that maps $g^n(h(z))$ to $h(z)$. Then $h=\varphi\circ h_0\circ f^n$ in a neighborhood of $z$. Thus $h$ is holomorphic on $f^{-n}(\mathcal D_f)$ except possibly at the finitely many points of $h^{-1}(\Crit(g^n)\cup\{\infty\})$ in this set. These singularities are removable by continuity in local coordinates on $\Chat$. The map $h$ is conformal on $ F(f)$ by~\eqref{eq:1.1}, and the conclusion follows from~(i).
\end{proof}

\section{Boundaries of bounded hyperbolic components}
\label{sec:7}

To prove Theorem~\ref{thm:1.4}, we first study separation by rational external rays and its persistence under perturbation. We then combine these results with the common Fatou mapping scheme of a bounded hyperbolic component.
\subsection{Separation by rational external rays}
\label{sub:7.1}

Let $f$ be a polynomial with connected Julia set. For monic $f$, we normalize the B\"ottcher coordinate $\Phi_f$ by $\Phi_f(z)/z\to1$ as $z\to\infty$. We use the same B\"ottcher coordinate for $f$ and $f^q$, so $R_{f^q}(\theta)=R_f(\theta)$ for every $q\ge1$. A point is \textbf{prerepelling} if its forward orbit contains a repelling periodic point.

We say that two distinct external rays landing at $b$ \emph{separate} $x$ and $y$ if the Jordan curve formed by the two rays together with $b$ and $\infty$ separates $x$ and $y$ in $\Chat$.

\begin{lemma}\label{lem:7.1}
Let $F$ be a polynomial of degree at least two whose Julia set is connected. Let $L\subset J(F)$ be a full continuum such that $F(L)\subset L$. Suppose that every fixed point of $F$ in $L$ is repelling. If $x\in L$ has an infinite forward orbit, then two rational external rays of $F$ land at a common point $b$ and separate $x$ and $F(x)$. Moreover, $F^r(b)$ is a fixed point of $F$ in $L$ for some $r\ge0$.
\end{lemma}

\begin{proof}
Let $A$ be the set of fixed points of $F$ in $L$ and let $A_r=F^{-r}(A)$ for $r\ge0$, where we take all preimages in $\C$. For each $v\in A_r$, let $\Lambda_v$ be the union of $\{v\}$ and all external rays landing at $v$. By~\cite[Theorem~2.1]{b19}, the external rays landing at each point of $A$ form a nonempty finite family of periodic rays. Their pullbacks under $F^r$ are precisely the external rays landing at points of $A_r$. These rays are rational and finite in number. By the local form of $F^r$, at least one of them lands at each point of $A_r$. Set $\Gamma_r=\bigcup_{v\in A_r}\Lambda_v$. Then
\[
 \Gamma_r\subset\Gamma_{r+1}
 \quad\text{and}\quad F^{-1}(\Gamma_r)=\Gamma_{r+1}.
\]

Since $x$ has an infinite forward orbit, neither $x$ nor $F(x)$ belongs to any $\Gamma_r$. Suppose that no pair of external rays as in the statement separates $x$ and $F(x)$. Then for each $v\in A_r$, the points $x$ and $F(x)$ lie in the same sector $S_v$ of $\C\setminus\Lambda_v$.

Let $U_r$ be the component of $\C\setminus\Gamma_r$ containing $x$. We claim that $U_r=\bigcap_{v\in A_r}S_v$, where the empty intersection is understood to be $\C$. Starting from the vertex $\infty$ on $\Chat$, we add the sets $\Lambda_v$ one at a time. Each $\Lambda_v$ lies in a single complementary component $W$ of the preceding graph. If $k$ rays land at $v$, we add one vertex and $k$ edges. By Euler's formula, the number of complementary components increases by $k-1$. Thus $W$ splits into exactly $k$ components. Each component lies in a single sector at $v$. Since every sector intersects $W$ near $v$, each contains exactly one of these components. All other complementary components remain unchanged. Hence at each step, the component containing $x$ is obtained by intersecting the previous one with $S_v$. The claim follows by induction. In particular, $F(x)\in U_r$.

Set $X_r=L\cap\cl{U_r}$. We have $X_r=L\cap\bigcap_{v\in A_r}\cl{S_v}$. Indeed, since $L\cap\partial S_v\subset\{v\}$, each point on the right-hand side lies on at most one sector boundary. If it lies on $\partial S_v$, it can be approached from $S_v$ while remaining in all the other open sectors.

To prove that $X_r$ is connected, it suffices to show that $C\cap\cl{S_v}$ is connected for every continuum $C\subset L$ containing $x$ and every $v\in A_r$. If $v\notin C$, then $C$ is disjoint from $\partial S_v$. Since $x\in C\cap S_v$, we have $C\subset S_v$. If $v\in C$, the map
\[
C\to C\cap\cl{S_v},\qquad
z\mapsto
\begin{cases}
	z,& z\in C\cap\cl{S_v},\\
	v,& z\in C\setminus S_v
\end{cases}
\]
is continuous. Hence $C\cap\cl{S_v}$ is connected. Applying this argument successively to the closed sectors $\cl{S_v}$, we conclude that $X_r$ is a continuum.

Since the continua $X_r$ are nested, $X=\bigcap_{r\geq0}X_r$ is a continuum containing $x$ and $F(x)$. As $F^{-1}(\Gamma_r)=\Gamma_{r+1}$, the connected set $F(U_{r+1})$ is disjoint from $\Gamma_r$ and contains $F(x)\in U_r$. Hence $F(U_{r+1})\subset U_r$. By continuity and $F(L)\subset L$, we obtain $F(X_{r+1})\subset X_r$ for every $r\geq0$. Thus $F(X)\subset X$.

Now set $Y=\bigcap_{j\geq 0}F^j(X)$. Since the continua $F^j(X)$ are nested, $Y$ is a continuum and $F(Y)\subset Y$. For each $y\in Y$, the nonempty compact sets $F^{-1}(y)\cap F^j(X)$ are nested and hence have a common point. Thus $F(Y)=Y$. Since $L$ is full and has empty interior, $\C\setminus Y$ contains the dense connected set $\C\setminus L$. Hence $Y$ is full. Suppose that $Y=\{a\}$. Then $F^j(x)$ converges to the repelling fixed point $a$. By local expansion at $a$, the orbit of $x$ eventually reaches $a$, a contradiction.

By Theorem~\ref{thm:3.1}, some fixed point $a\in Y$ has a landing external ray that is not fixed by $F$. Since $a\in A$, we have $Y\setminus\{a\}\subset S_a$. As in the proof of Lemma~\ref{lem:3.2}, $F$ maps points of $S_a$ sufficiently close to $a$ into a different sector. Since $Y$ is a non-singleton continuum, this contradicts $F(Y)=Y$.
\end{proof}

Now we show that the separation in Lemma~\ref{lem:7.1} persists under perturbation if the orbit of the landing point is disjoint from the critical set.

\begin{lemma}\label{lem:7.2}
	Let $f\in\mathcal C_d$ and let $\theta_1,\theta_2\in \mathbb Q/\mathbb Z$ be distinct. Suppose that $R_f(\theta_1)$ and $R_f(\theta_2)$ land at a common prerepelling point $b$ and that $\orb_f(b)\cap\Crit(f)=\varnothing$. Then for every $g\in\mathcal C_d$ sufficiently close to $f$, the rays $R_g(\theta_1)$ and $R_g(\theta_2)$ land at a common point $b_g$, and $b_g\to b$ as $g\to f$. Set
	\[
	\Lambda_g=R_g(\theta_1)\cup R_g(\theta_2)\cup\{b_g,\infty\}.
	\]
	Suppose that $\Lambda_f$ separates $x$ and $y$. If $g_j\to f$ in $\mathcal C_d$, $x_j\to x$ and $y_j\to y$, then $\Lambda_{g_j}$ separates $x_j$ and $y_j$ for all sufficiently large $j$.
\end{lemma}

\begin{proof}
We adapt the proof of~\cite[Lemma~B.1]{b15}. We first construct a local contraction near $b$ for all $g$ sufficiently close to $f$.

Since $b$ is prerepelling and both angles are rational, we can choose integers $s\geq0$ and $p\geq1$ such that $a=f^s(b)$ is a repelling fixed point of $f^p$ and $d^{s+p}\theta_i=d^s\theta_i$ in $\T$ for $i=1,2$.

Since $\orb_f(b)\cap\Crit(f)=\varnothing$, we have $(f^{s+p})'(b)\neq0$. Applying the implicit function theorem, we obtain a holomorphic function $\psi_g(z)$ of $(g,z)$ near $(f,b)$ such that $\psi_f(b)=b$ and $g^{s+p}(\psi_g(z))=g^s(z)$. Differentiating at $(g,z)=(f,b)$, we obtain
\[
\psi_f'(b)=\frac{(f^s)'(b)}{(f^{s+p})'(b)}
=\frac{1}{(f^p)'(a)}.
\]
Since $a$ is repelling, $|\psi_f'(b)|<1$. We can therefore choose a disk $B$ centered at $b$ and a constant $0<\lambda<1$ such that, for all $g$ sufficiently close to $f$, the map $g^{s+p}$ is univalent on $B$, $\psi_g(\cl B)\subset B$ and $\sup_B|\psi_g'|\leq\lambda$. Let $b_g$ be the unique fixed point of $\psi_g$ in $B$. Then $b_f=b$ and $b_g\to b$ as $g\to f$.

Fix $\theta\in\{\theta_1,\theta_2\}$. For $g\in\mathcal C_d$, set $r_g(t)=\Phi_g^{-1}(e^{t+2\pi i\theta})$ for $0<t<\infty$ and $r_g(\infty)=\infty$. Near $\infty$, the normalized inverse B\"ottcher maps depend continuously on $g$. Since $g$ has no critical points in $\C\setminus K(g)$, we can pull back along the ray by local inverse branches of $g$. Thus $(g,t)\mapsto r_g(t)$ is continuous for $0<t\le\infty$.

Set $\Delta=d^p$ and choose $t_0>0$ such that $r_f((0,t_0])\subset B$. By continuity, $r_g([t_0/\Delta,t_0])\subset B$ for all $g\in\mathcal C_d$ sufficiently close to $f$. We show that
\[
r_g(t/\Delta)=\psi_g(r_g(t)),
\qquad t_0/\Delta\leq t\leq t_0.
\]
Indeed, since $d^{s+p}\theta=d^s\theta$, we have
\[
g^{s+p}(r_g(t/\Delta))
=g^s(r_g(t))
=g^{s+p}(\psi_g(r_g(t))).
\]
Thus $r_g(t/\Delta)$ and $\psi_g(r_g(t))$ are lifts of the same path under the covering $g^{s+p}:\C\setminus K(g)\to\C\setminus K(g)$. At $t=t_0$, both lifts lie in $B$ and hence coincide by the univalence of $g^{s+p}$ on $B$. The equality follows from the uniqueness of path lifting.

Since $\psi_g(B)\subset B$, we also have $r_g([t_0/\Delta^2,t_0/\Delta])\subset B$. Repeating the argument, we obtain
\[
r_g(t/\Delta^n)=\psi_g^n(r_g(t)),\qquad
|r_g(t/\Delta^n)-b_g|\leq\lambda^n\diam B
\]
for $t_0/\Delta\leq t\leq t_0$ and $n\geq0$. Hence $r_g(t)\to b_g$ uniformly in $g$ as $t\to0$. Since $\psi_g$ is independent of $\theta$, both rays land at $b_g$.

Set $r_g(0)=b_g$ for each angle. By the uniform convergence at $t=0$ and continuity for $0<t\leq\infty$, we can parametrize $\Lambda_g$ so that the parametrizations converge uniformly in the spherical metric to that of $\Lambda_f$ as $g\to f$.

Suppose that $\Lambda_f$ separates $x$ and $y$. Choose closed spherical disks about $x$ and $y$ in distinct components of $\Chat\setminus\Lambda_f$. For all large $j$, the shorter spherical geodesics joining corresponding points of $\Lambda_f$ and $\Lambda_{g_j}$ define a homotopy disjoint from both disks. Hence $\Lambda_{g_j}$ is not null-homotopic in $\Chat\setminus\{x,y\}$ and separates $x$ and $y$. The two disks therefore lie in distinct components of $\Chat\setminus\Lambda_{g_j}$ and contain $x_j$ and $y_j$, respectively, for all large $j$.
\end{proof}

\subsection{Finite renormalizability on the boundary}
\label{sub:7.2}

\begin{lemma}\label{lem:7.3}
Let $\mathcal H\subset\mathrm{Poly}_d$ be a bounded hyperbolic component. Then $\cl{\mathcal H}\subset\mathcal C_d$. For each integer $q\ge1$, there exist integers $0\le m<n$ such that for every $g\in\mathcal H$ and every $c'\in\Crit(g)$, the points $g^{qm}(c')$ and $g^{qn}(c')$ lie in the same bounded periodic Fatou component of $g$.
\end{lemma}

\begin{proof}
By Milnor~\cite[\S2]{b26}, $\mathcal H\subset\mathcal C_d$. Since $\mathcal C_d$ is compact, $\cl{\mathcal H}\subset\mathcal C_d$.

For $g\in\mathcal H$, the vertices of its Fatou mapping scheme correspond to the bounded Fatou components $W$ containing a critical or postcritical point of $g$. The map on the vertices is induced by $W\mapsto g(W)$. By Milnor~\cite[Definition~1.2 and Theorem~5.1]{b26}, all polynomials in $\mathcal H$ have isomorphic Fatou mapping schemes. Let $\sigma$ denote the map on the vertices of the common scheme.

Fix $q\ge1$. Since the vertex set is finite, $\sigma^{qm}=\sigma^{qn}$ for some $0\le m<n$. For $c'\in\Crit(g)$, let $v$ correspond to the Fatou component containing $c'$. Then $g^{qm}(c')$ and $g^{qn}(c')$ lie in the component corresponding to $\sigma^{qm}(v)=\sigma^{qn}(v)$. This component is periodic since $\sigma^{q(n-m)}$ fixes $\sigma^{qm}(v)$.
\end{proof}

We next recall a finiteness theorem of Inou~\cite[Theorem~2.4]{b17}, \cite[Theorem~3.5]{Inou2002}.

\begin{theorem}\label{thm:7.1}
Let $f\in\mathcal C_d$ and $c\in\Crit(f)$. For each integer $p\ge1$, only finitely many classes in $\mathcal R(f,c)$ have filled Julia sets containing a periodic point of $f$ of exact period $p$.
\end{theorem}

\begin{proof}[Proof of Theorem~\ref{thm:1.4}]
Let $\mathcal H\subset\mathrm{Poly}_d$ be a bounded hyperbolic component and let $f\in\partial\mathcal H$. By Lemma~\ref{lem:7.3}, $f\in\mathcal C_d$. Suppose that $\mathcal R(f,c)$ is infinite for some $c\in\Crit(f)$.

Let $S$ be the union of all nonrepelling cycles of $f$ in $\C$ and all cycles that intersect a critical orbit. The first family is finite by the Fatou--Shishikura inequality~\cite{b30}. The second is finite since each critical orbit intersects at most one~cycle. Applying~Theorem~\ref{thm:7.1} to each period occurring in $S$, we can choose a renormalization $G=f^q|_U:U\to V$ of $f$ about $c$ such that $K_0=K(G)$ is disjoint from $S$.

Since $K_0$ is connected, it contains every critical point of $G$, in particular $c$. Suppose that $c$ is preperiodic for $f$. Then $f^{qj}(c)=G^j(c)\in K_0\cap S$ for all sufficiently large $j$, a contradiction. Hence $\orb_f(c)$ is infinite.

We claim that $K_0\subset J(f)$. Otherwise some Fatou component $W$ of $f$ intersects $K_0$. Since $\partial K_0\subset J(f)$ by Lemma~\ref{lem:4.3}, we have $W\subset K_0$. As $f^q(K_0)=K_0$, we have $f^{qj}(W)\subset K_0$ for every $j\ge0$. By Sullivan's no-wandering-domain theorem~\cite{b31}, some $f^{qj}(W)$ is a bounded periodic Fatou component of $f$. Its closure contains an attracting or parabolic periodic point or the center of a Siegel disk. In each case $K_0\cap S\ne\varnothing$, a contradiction.

For the period $q$ of $G$, choose $m<n$ as in Lemma~\ref{lem:7.3}. Set
\[
 F=f^{q(n-m)},\qquad x=f^{qm}(c),\qquad y=f^{qn}(c)=F(x).
\]
Then $K_0$ is a full continuum in $J(F)=J(f)$ and $F(K_0)=K_0$. The point $x\in K_0$ has an infinite forward orbit under $F$. Every fixed point of $F$ in $K_0$ lies on a repelling cycle of $f$ since $K_0\cap S=\varnothing$. Hence it is repelling for $F$ as well.

By Lemma~\ref{lem:7.1}, two rational external rays of $F$ land at a common point $b$ and separate $x$ and $y$. These rays are also external rays $R_f(\theta_1)$ and $R_f(\theta_2)$ of $f$. For some $r\ge0$, $a=F^r(b)$ is a fixed point of $F$ in $K_0$. Thus $b$ is prerepelling for $f$. We also have $\orb_f(b)\cap\Crit(f)=\varnothing$. Indeed, if a critical point of $f$ lies on the orbit of $b$, its orbit enters the cycle of $a$, contrary to $a\notin S$.

Choose $g_j\in\mathcal H$ converging to $f$. Since $g_j'\to f'$ locally uniformly, Rouch\'e's theorem allows us to choose $c_j\in\Crit(g_j)$ such that $c_j\to c$. Then
\[
 x_j=g_j^{qm}(c_j)\to x,\qquad y_j=g_j^{qn}(c_j)\to y.
\]
By Lemma~\ref{lem:7.2}, for all large $j$ the rays $R_{g_j}(\theta_1)$ and $R_{g_j}(\theta_2)$ land at a common point $b_{g_j}$ and the Jordan curve $\Lambda_{g_j}$ separates $x_j$ and $y_j$.

By Lemma~\ref{lem:7.3} and the choice of $m$ and $n$, $x_j$ and $y_j$ lie in the same bounded Fatou component of $g_j$ for every $j$. Both external rays lie in the basin of infinity and $b_{g_j}\in J(g_j)$. Hence $\Lambda_{g_j}$ is disjoint from this component and cannot separate $x_j$ and $y_j$. This contradiction proves the theorem.
\end{proof}

\begin{proof}[Proof of Corollaries~\ref{cor:1.3} and~\ref{cor:1.4}]
By Lemma~\ref{lem:7.3} and Theorem~\ref{thm:1.4}, the polynomials in both corollaries satisfy the hypotheses of Theorem~\ref{thm:1.1}. Corollary~\ref{cor:1.3} follows from Theorems~\ref{thm:1.1} and~\ref{thm:1.3}.

For Corollary~\ref{cor:1.4}, by Corollary~\ref{cor:1.2}(ii), there exists an affine conjugacy $A(z)=\zeta z+b$ agreeing with $h_0$ near infinity. Comparing the coefficients of $z^d$ and $z^{d-1}$ in $A\circ f=g\circ A$, we obtain $\zeta^{d-1}=1$ and $b=0$. Thus $g(\zeta z)=\zeta f(z)$, where $\zeta=\lim_{z\to\infty}h_0(z)/z$. In particular, if $\zeta=1$, then $f=g$.
\end{proof}
\begingroup \small \pdfbookmark[1]{References}{references}

\medskip
\noindent\textbf{Ning Gao}\\
Academy of Mathematics and Systems Science,\\
Chinese Academy of Sciences, Beijing, 100190, P.~R. China.\\
\href{mailto:gaoning@amss.ac.cn}{\texttt{gaoning@amss.ac.cn}}

\medskip
\noindent\textbf{Wenjuan Peng}\\
State Key Laboratory of Mathematical Sciences, Academy of Mathematics and Systems Science,\\
Chinese Academy of Sciences, Beijing, 100190, P.~R. China.\\
\href{mailto:wenjpeng@amss.ac.cn}{\texttt{wenjpeng@amss.ac.cn}} \par \endgroup
\end{document}